\documentclass[12pt]{amsart}
\usepackage[margin=1.2in]{geometry}
\usepackage{amsmath,amssymb,amsthm,mathtools}
\usepackage{graphicx}
\usepackage[dvipsnames]{xcolor}
\usepackage{booktabs}
\usepackage[colorlinks=true,linkcolor=blue!50!black,citecolor=blue!50!black,urlcolor=blue!50!black]{hyperref}
\usepackage{enumitem}

\newtheorem{theorem}{Theorem}[section]
\newtheorem{proposition}[theorem]{Proposition}
\newtheorem{lemma}[theorem]{Lemma}
\newtheorem{corollary}[theorem]{Corollary}
\newtheorem{conjecture}[theorem]{Conjecture}
\theoremstyle{definition}
\newtheorem{definition}[theorem]{Definition}
\newtheorem{assumption}[theorem]{Assumption}
\newtheorem{example}[theorem]{Example}
\theoremstyle{remark}
\newtheorem{remark}[theorem]{Remark}

\newcommand{\R}{\mathbb{R}}
\newcommand{\N}{\mathbb{N}}
\newcommand{\Pm}{\Pi_m}
\newcommand{\fp}[2]{\bigl[#1,#2\bigr]}          
\newcommand{\fpz}[3]{\bigl[#1,#2\bigr]_{#3}}     
\DeclareMathOperator*{\argmin}{arg\,min}
\title[Hermite--Birkhoff data and singular-weight MLS]{Exact reproduction of Hermite--Birkhoff
data by singular-weight moving least squares}
\author{David Figueiras-Garcia}
\address{Independent researcher, Seattle, Washington, USA}
\email{d.figueiras.garcia@gmail.com}
\dedicatory{\upshape Independent researcher, Seattle, Washington, USA\\
\texttt{d.figueiras.garcia@gmail.com}}
\subjclass[2020]{Primary 41A05; Secondary 41A63, 65D05, 65D15}
\keywords{Moving least squares, Hermite--Birkhoff interpolation, scattered data, singular weights,
meshfree methods, error representation, convergence rates}

\usepackage{placeins}
\begin{document}

\begin{abstract}
Interpolating moving least squares with weights singular at the nodes reproduces function values
exactly. Komargodski and Levin proposed using the same singular weights for derivative data,
proved that this interpolates values and first derivatives in one dimension, and conjectured that
the exponent $2k$ suffices for derivatives up to order $k$. We ask which linear differential data
$q(D)f(x_i)$, in arbitrary finite sets at scattered nodes in any dimension, the method
reproduces exactly, and answer through an exact representation of the error in every datum. Near a node, the local fit is the polynomial fixed by that node's data, plus a part
these data cannot see, plus a remainder damped by $|x-x_i|^\alpha$, with $\alpha$ the (even) order of the
weight singularity; under the Fischer pairing, multiplication by $|x-x_i|^\alpha$ is
adjoint to $\Delta^{\alpha/2}$. Hence a datum is reproduced if (i) every derivative of its symbol
$q$ lies in the span of the symbols at that node and (ii) $\Delta^{\alpha/2}q=0$.
Under a unisolvency condition, (ii) is necessary at leading order, and (i) is needed only when the
minimizer at the other nodes moves. For classical Hermite data of order $k$, all data are
reproduced for all values if $\alpha>k$ and, if the other nodes' data are unisolvent by
themselves, only then; this proves the conjecture in a sharpened form.
We give exact counterexamples, in one and two dimensions, to the claim that derivatives
prescribed at points without function values are interpolated, and a completion that makes such
data exact. With compactly supported $C^\infty$ weights, degree-$m$ local polynomials, separated nodes,
homogeneous data scaled with the support radius and a local norming condition, the interpolant's
derivatives of order $|\beta|\le m$ converge at rate $h^{m+1-|\beta|}$, $h$ the fill distance,
uniformly up to the nodes. Experiments in one to three dimensions confirm the theory datum by datum.
\end{abstract}

\maketitle

\section{Introduction}\label{sec:intro}
In moving least squares (MLS) the polynomial $p_x$ fitted at an evaluation point $x$ depends on
$x$, and the output is $u(x)=p_x(x)$. A derivative of the output therefore includes the variation
of the fit. For a nodal condition $q(D)f(x_i)=y_q$ this distinction matters: even if the limiting
polynomial at $x_i$ satisfies the condition, it does not follow that $q(D)u(x_i)=y_q$.

MLS goes back to McLain~\cite{McLain1974,McLain1976} and Lancaster and
\v{S}alkauskas~\cite{LancasterSalkauskas1981}; its approximation theory is due to
Levin~\cite{Levin1998} and Wendland~\cite{Wendland2005}. When the weights are singular at the
nodes, $w_i(x)=|x-x_i|^{-\alpha}$, the approximant interpolates function
values~\cite{LancasterSalkauskas1981}. In computations we multiply $|x-x_i|^{-\alpha}$ by a smooth
factor with compact support (Section~\ref{sec:convergence-theory}), which makes the method local;
the exactness results hold for any smooth positive factor near the node.

For derivative data, Komargodski and Levin~\cite{KomargodskiLevin2006} proposed giving value and
derivative observations at a node the same singular weight. They proved that this interpolates
values and first derivatives in one dimension, reported that for data up to second derivatives
$\alpha=2$ is not enough while $\alpha=4$ works, conjectured that $\alpha=2k$ suffices for
derivatives up to order $k$, and stated that the method also interpolates directional derivatives
prescribed at points that carry no function value. To our knowledge these questions have
remained open. We allow finite sets of linear differential functionals with polynomial symbols at
each node, under independence of the observations at each node and joint polynomial unisolvency.
These conditions make the fit well posed; exact reproduction of a differential observation is a
further question, and it is the subject of this paper.

\paragraph{Relation to prior work.} Interpolation of Hermite--Birkhoff data, including
derivatives at points without a prescribed value, is not new. Kernel methods build the
derivatives into the kernel matrix~\cite{Wu1992,NarcowichWard1994}, and minimum Sobolev norm
interpolation uses global polynomials~\cite{ChandrasekaranGormanMhaskar2018}; both require a
global system. Local methods of Shepard type blend fixed local polynomials with singular weights:
Farwig's Shepard--Taylor operator interpolates derivatives up to order $r$ when the exponent of
the weights exceeds $r$~\cite{Farwig1986}, see also~\cite[\S3]{DellAccioDiTommasoSurvey};
Coman~\cite{Coman1998} treats Birkhoff-type data; Allasia and Bracco~\cite{AllasiaBracco2012}
interpolate prescribed partial derivatives at each node by cardinal basis functions, but gaps in
the lower-order data reduce polynomial exactness, even below constants if a value is missing; and
Dell'Accio and Di Tommaso~\cite{DellAccioDiTommaso2016} recover it for bivariate data satisfying a
completeness condition, with unisolvent local problems on triangles~\cite[\S3.4]{DellAccioDiTommasoSurvey}; for Birkhoff data, Dell'Accio, Di
Tommaso and Hormann~\cite{DellAccioDiTommasoHormann2018} combine local polynomial interpolants by
multinode rational basis functions. Derivative data have been built into
moving least-squares fits in meshless methods~\cite{AtluriChoKim1999}, derivative-input moving
fits and their error analysis appear for generalized reproducing-kernel and GMLS
schemes~\cite{BehzadanShodjaKhezri2011}, and generalized MLS approximates derivatives and other
functionals from values~\cite{MirzaeiSchabackDehghan2012}. In chemistry, interpolating MLS with
nearly singular weights and with gradients~\cite{TokmakovWagnerMinkoffThompson2007}, and also
Hessians~\cite{DawesThompsonGuoWagnerMinkoff2007,DawesThompsonWagnerMinkoff2008}, as additional least-squares rows is a standard tool
for fitting potential energy surfaces. For
interpolating MLS with function values, Farwig~\cite{Farwig1986JCAM}, Sonar~\cite{Sonar2005} and
Netuzhylov, Sonar and Yomsatieankul~\cite{NetuzhylovSonarYomsatieankul2007} analyze the actual
derivatives of the interpolant at the nodes. Differentiation-invariant symbol spaces already occur
in ideal interpolation~\cite{deBoorRon1990,deBoor2005} and in regular multivariate Hermite
interpolation~\cite{SauerXu1995}. The fitting
problem studied here adds a component of the local polynomial that the data at a node cannot see
and that moves with $x$; the question is which observations the actual moving output reproduces,
and why some fail.

We call the method SWIMLS (singular-weight interpolating moving least squares) and analyze it
for arbitrary finite sets of linear differential data $q(D)f(x_i)$ at each node, in any
dimension. Its definition is not new; the contributions of this paper are the theory below,
which explains when and why it reproduces the data, and the resulting answers to the questions
of~\cite{KomargodskiLevin2006}. The analysis rests on two elementary tools, the Fischer pairing of a symbol with a
polynomial and a structure theorem for the local fit near a node, and it leads to an exact
formula for the error in each datum.

\paragraph{Contributions.}
\begin{enumerate}[label=(\arabic*)]
  \item A structure theorem for SWIMLS near a node (Theorem~\ref{thm:structure}), which splits
        the local fit into the part the data at the node see, the part they do not see, and a
        remainder of order $|x-x_i|^\alpha$; and an exact representation of the error in any
        differential datum (Theorems~\ref{thm:error} and~\ref{thm:error-frozen}), which is a finite expansion in
        iterated Laplacians of its symbol when the symbols at the node are closed under
        differentiation (Theorem~\ref{thm:expansion}). That the
        interpolant is $C^\infty$ also follows from Levin's Backus--Gilbert argument
        (Remark~\ref{rem:bg}).
  \item A sufficient condition for exact reproduction of a datum $q(D)f(x_i)$: closure of the
        symbol under differentiation and $\Delta^{\alpha/2}q=0$ (Corollary~\ref{cor:exact}).
        The second condition cannot be dropped: it is necessary at leading order when the data
        at the other nodes are unisolvent by themselves (Proposition~\ref{prop:necessity}
        and Remark~\ref{rem:necessity-hyp}).
  \item The role of the first condition: when the minimizer of the ``frozen'' problem at the
        other nodes does not move near $x_i$, every datum with $\Delta^{\alpha/2}q=0$ is
        reproduced, whether or not the first condition holds (Theorem~\ref{thm:frozen}), e.g.\
        for a single other node or locally proportional weights; when the first condition fails
        only at first order, the error is given explicitly by Proposition~\ref{prop:firstorder};
        and for pure power weights a datum is either always reproduced or not reproduced for
        generic node positions (Proposition~\ref{prop:dichotomy}). With two nodes, pure power weights, D-invariant symbols at the node and data at the other
        node unisolvent by themselves, a datum with $\Delta^{\alpha/2}q\ne0$ and
        $\Delta^\alpha q=0$ is never reproduced for all data (Proposition~\ref{prop:twonodes}), while for $\Delta^\alpha q\ne0$ exact cancellation can
        occur at special positions (Example~\ref{ex:cancellation}).
  \item For classical Hermite data of order $k$: all data are reproduced when $\alpha>k$, and
        this is sharp when the data at the other nodes are unisolvent by themselves
        (Corollaries~\ref{cor:hermite} and~\ref{cor:sharp}); when $\alpha\le k$
        the error is the linear functional $q\mapsto\fpz{\Delta^{\alpha/2}q}{\tau}{x_i}$ of the
        datum. This proves the conjecture of~\cite[\S3]{KomargodskiLevin2006} that $\alpha=2k$
        suffices, and sharpens it for $k\ge3$.
  \item Exact counterexamples in one and two dimensions to the extension claimed
        in~\cite[\S3]{KomargodskiLevin2006} (Propositions~\ref{prop:kl}
        and~\ref{prop:kl2}), and a completion procedure that makes every datum with $\Delta^{\alpha/2}q=0$ exact, gaps or
        not (Proposition~\ref{prop:completion}).
  \item A convergence theorem for compactly supported $C^\infty$ singular weights
        (Theorem~\ref{thm:convergence}): $|D^\beta(u-f)|\le C\delta^{m+1-|\beta|}$ for
        $|\beta|\le m$, for separated nodes, homogeneous data scaled with the support radius
        $\delta$, and a local norming condition, uniformly up to the nodes.
        This extends Levin's approximation-order theorem for moving least squares with function
        values~\cite{Levin1998} to Hermite--Birkhoff data, uniformly up to the nodes; for
        interpolating moving least squares with values, related derivative estimates are stated
        in~\cite{SunWangChengHuang2015}.
  \item Numerical experiments in one, two and three dimensions that confirm each of these
        statements datum by datum, based on a numerically stable evaluator of SWIMLS.
\end{enumerate}

\paragraph{Outline.} Section~\ref{sec:example} shows the method and both failure mechanisms on
a one-dimensional example. Section~\ref{sec:setting} fixes notation, Section~\ref{sec:main}
contains the exactness theory,
Section~\ref{sec:birkhoff} treats derivatives at points without values, and
Section~\ref{sec:convergence-theory} proves convergence for compactly supported weights.
Section~\ref{sec:numerics} reports the experiments and Section~\ref{sec:conclusions} concludes and lists open
problems. Appendices~\ref{sec:evaluation} and~\ref{sec:verification} describe the numerical
evaluator and how the nodal error was measured.

\section{A one-dimensional example}\label{sec:example}
\begin{figure}[t]
  \centering
  \includegraphics[width=\textwidth]{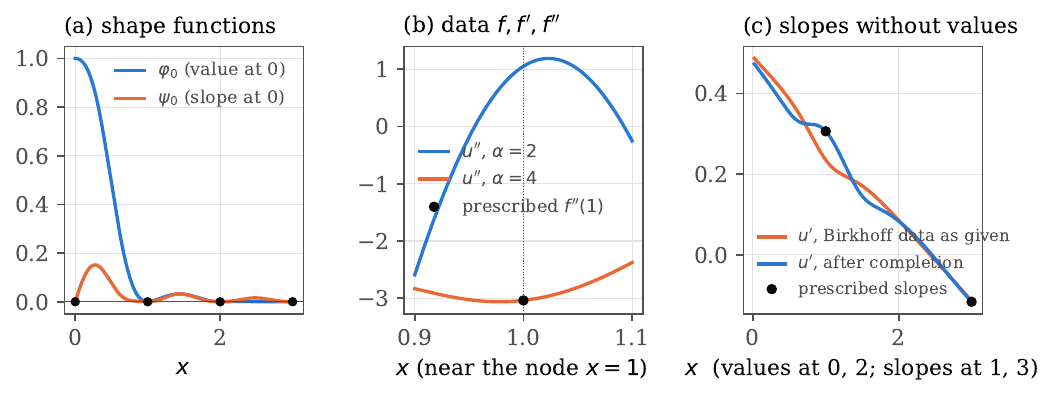}
  \caption{The one-dimensional example, with pure power weights $|x-x_i|^{-\alpha}$. (a) Shape functions for the value and the slope at
  $x=0$ (nodes $0,1,2,3$, $m=2$, $\alpha=2$). (b) Data $f,f',f''$ of $f(x)=\sin2x+0.3x^2$ at the nodes: $u''$ near the
  node $x=1$ for $\alpha=2$ and $\alpha=4$; only $\alpha=4$ reproduces $f''(1)$
  (Corollary~\ref{cor:hermite}). (c) Values at $0,2$ and slopes at $1,3$ of $g(x)=\sin1.5x+0.2x$, $m=2$: the slopes are not
  reproduced (compare Proposition~\ref{prop:kl}) until the data are completed
  (Proposition~\ref{prop:completion}).}
  \label{fig:1d}
\end{figure}

Take the nodes $x_i=i$, $i=0,1,2,3$, prescribe values $f_i$ and slopes $f'_i$, and fix the
exponent $\alpha=2$. At every point $x$ that is not a node, let $p_x$ be the quadratic
polynomial that minimizes
\begin{equation}\label{eq:J1d}
  J_x(p)=\sum_{i=0}^{3}\frac{\bigl(p(x_i)-f_i\bigr)^2+\bigl(p'(x_i)-f'_i\bigr)^2}{(x-x_i)^2},
\end{equation}
and set $u(x):=p_x(x)$. The minimizer is linear in the data, so
$u=\sum_i\bigl(f_i\varphi_i+f'_i\psi_i\bigr)$ with shape functions $\varphi_i,\psi_i$; two of
them are shown in Figure~\ref{fig:1d}(a). They have the cardinal property of Hermite
interpolation: $\varphi_i(x_j)=\delta_{ij}$, $\varphi_i'(x_j)=0$, $\psi_i(x_j)=0$ and
$\psi_i'(x_j)=\delta_{ij}$. Nothing in~\eqref{eq:J1d} uses the ordering of the nodes or a mesh,
and the same definition works with any number of nodes in any dimension.

Why are the slopes reproduced? Near the node $x_1=1$, multiply~\eqref{eq:J1d} by $(x-1)^2$. The
first term becomes $(p(1)-f_1)^2+(p'(1)-f'_1)^2$ and the others are multiplied by the small
factor $t=(x-1)^2$. Write the quadratic as $p=p^*+r+c\,(y-1)^2$, where $p^*$ is the line with
value $f_1$ and slope $f'_1$ at $1$ and $r$ is a linear polynomial: the node data see $r$ but
not $c$. Balancing the two parts of the functional gives $r=O(t)$, while $c$ is determined by
the other nodes. Section~\ref{sec:main} makes this precise:
\[
  p_x(y)=p^*(y)+\nu(x)\,(y-1)^2+(x-1)^2\,\sigma(x)(y),
\]
with smooth coefficients $\nu$ and $\sigma$. At $y=x$ both correction terms vanish to second
order at $x=1$, so $u(1)=f_1$ and $u'(1)=f'_1$.

The same picture explains what can go wrong. If we also prescribe second derivatives and use
local cubics, the correction $(x-1)^2\sigma(x)(x)$ contributes $2\sigma(1)(1)$ to $u''(1)$,
and the datum $f''(1)$ is missed (Figure~\ref{fig:1d}(b): $u''(1)=1.05$ against
$f''(1)=-3.04$). With $\alpha=4$ the correction is $(x-1)^4\sigma(x)(x)$, which does not
affect the second derivative, and $f''(1)$ is reproduced. This is the rule ``$\alpha$ larger
than the order of the data'' of Corollary~\ref{cor:hermite}.

The other failure concerns gaps in the data. Prescribe values at $0$ and $2$ and slopes at $1$
and $3$ (Figure~\ref{fig:1d}(c)). At $x_1=1$ the only datum, the slope, does not see constants. The
component $\nu_0(x)$ of $p_x$ along the constants is then chosen by the other nodes, it varies with $x$, and its
derivative $\nu_0'(1)$ adds to $u'(1)$. The prescribed slope $0.306$ comes out as
$0.235$. Adding an estimate of the missing values $f(1)$ and $f(3)$ to the data, by any
method, restores exactness (Proposition~\ref{prop:completion}); the slopes are then reproduced
exactly (to the accuracy of the finite differences used to check this).

\section{Setting and notation}\label{sec:setting}

\subsection{Polynomials, symbols and the Fischer pairing}
For $d\ge1$ and $m\ge0$ let $\Pm=\Pi_m(\R^d)$ be the real polynomials of total degree at most
$m$. Multi-indices are $\beta\in\N_0^d$, with $|\beta|=\sum_j\beta_j$, $\beta!=\prod_j\beta_j!$,
$D^\beta=\partial^{|\beta|}/\partial x_1^{\beta_1}\cdots\partial x_d^{\beta_d}$. A polynomial
$q(\xi)=\sum_\beta q_\beta\xi^\beta$, called a \emph{symbol}, defines the differential operator
$q(D)=\sum_\beta q_\beta D^\beta$. We write $\partial^\gamma q$ for derivatives of a symbol with
respect to $\xi$, and $\Delta q=\sum_j\partial_j^2q$.

For a symbol $q$, a smooth function $g$ and a point $z$ we set
\begin{equation}\label{eq:pairing}
  \fpz{q}{g}{z} := \bigl(q(D)g\bigr)(z), \qquad \fp{q}{g}:=\fpz{q}{g}{0}.
\end{equation}
For polynomials $q,p$, $\fp{q}{p}=\sum_\beta\beta!\,q_\beta p_\beta$ is the \emph{Fischer inner
product}~\cite{Fischer1918,Shapiro1989}; it is positive definite on $\Pm$. Three elementary facts will be used.

\begin{lemma}[Fischer adjointness]\label{lem:fischer}
For symbols $q$ and polynomials $p$, $\fp{q}{z_jp}=\fp{\partial_jq}{p}$. Consequently
$\fp{q}{|z|^{2\ell}p}=\fp{\Delta^\ell q}{p}$ for every $\ell\in\N_0$, where
$|z|^2=\sum_jz_j^2$.
\end{lemma}

\begin{proof}
With $e_j$ the $j$-th unit multi-index,
$\fp{q}{z_jp}=\sum_\kappa\kappa!\,q_\kappa p_{\kappa-e_j}
=\sum_\lambda(\lambda+e_j)!\,q_{\lambda+e_j}p_\lambda
=\sum_\lambda\lambda!\,(\lambda_j+1)q_{\lambda+e_j}p_\lambda=\fp{\partial_jq}{p}$.
Multiplication by $|z|^2=\sum_jz_j\cdot z_j$ is therefore adjoint to $\sum_j\partial_j^2=\Delta$,
and the second statement follows by induction.
\end{proof}

Fischer's pairing and this adjointness go back to~\cite{Fischer1918}; see
also~\cite{Shapiro1989}. They give an orthogonal decomposition that explains the role of the
operator $\Delta^{\alpha/2}$ below.

\begin{remark}\label{rem:decomposition}
For $\mu,\ell\in\N_0$ with $2\ell\le \mu$,
\begin{equation}\label{eq:decomposition}
  \Pi_\mu=\ker\bigl(\Delta^\ell\big|_{\Pi_\mu}\bigr)\ \oplus\ |z|^{2\ell}\,\Pi_{\mu-2\ell},
\end{equation}
and the sum is orthogonal for the Fischer pairing. Indeed, $\fp{q}{|z|^{2\ell}p}=\fp{\Delta^\ell q}{p}=0$
for $\Delta^\ell q=0$ by Lemma~\ref{lem:fischer}, and the dimensions add up because
$\Delta^\ell\colon\Pi_\mu\to\Pi_{\mu-2\ell}$ is the adjoint of the injective multiplication by
$|z|^{2\ell}$, hence onto. Consequently, a symbol $q$ of degree at most $\mu$ annihilates every
multiple $|z|^{2\ell}p$ of degree at most $\mu$ if and only if $\Delta^\ell q=0$. For $\ell=1$ and
homogeneous polynomials this is a classical lemma of Calder\'on and
Zygmund~\cite{CalderonZygmund1964}, quoted in~\cite[Remark~2.5]{ToanMaiLongManh2026}, and in the form ``$P$ is divisible by
$|x-a|^2$ if and only if $q(D)P(a)=0$ for every harmonic $q$ of degree at most $\deg P$'' it is
Theorem~2.4 of~\cite{ToanMaiLongManh2026}, which studies Hermite interpolation with conditions
induced by harmonic polynomials; see also~\cite[Ch.~IV]{SteinWeiss1971} for the decomposition
into harmonic polynomials, and~\cite{deBoorRon1992} for the role of this pairing in polynomial
interpolation. With $\ell=\alpha/2$ it is the reason for condition~(ii)
below: along the diagonal, the remainder of the local fit near a node is a multiple of
$|z-x_i|^\alpha$ (Theorems~\ref{thm:structure} and~\ref{thm:error}), and the data that cannot see any such multiple are exactly the
$(\alpha/2)$-polyharmonic symbols.
\end{remark}

\begin{lemma}[Taylor expansion of operators]\label{lem:taylor}
Let $A=(A_1,\dots,A_d)$ and $B=(B_1,\dots,B_d)$ be commuting operators. For every symbol $q$,
$q(A+B)=\sum_{\gamma}\frac{1}{\gamma!}A^\gamma(\partial^\gamma q)(B)$ (a finite sum).
\end{lemma}

\begin{proof}
This is Taylor's formula $q(a+b)=\sum_\gamma\frac{a^\gamma}{\gamma!}(\partial^\gamma q)(b)$ for
the polynomial $q$, an identity in the commutative polynomial ring in $a,b$.
\end{proof}

\begin{lemma}\label{lem:harmonic-monomial}
Let $\ell\in\N_0$ and $\beta\in\N_0^d$. Then $\Delta^\ell\xi^\beta=0$ if and only if
$\sum_j\lfloor\beta_j/2\rfloor<\ell$.
\end{lemma}

\begin{proof}
By the multinomial formula,
$\Delta^\ell\xi^\beta=\sum_{|\kappa|=\ell}\frac{\ell!}{\kappa!}\,\partial^{2\kappa}\xi^\beta$,
and $\partial^{2\kappa}\xi^\beta=\frac{\beta!}{(\beta-2\kappa)!}\xi^{\beta-2\kappa}$ if
$2\kappa\le\beta$ and $0$ otherwise. Distinct $\kappa$ give distinct monomials and all
coefficients are positive, so $\Delta^\ell\xi^\beta\ne0$ if and only if some $\kappa$ with
$|\kappa|=\ell$ satisfies $2\kappa\le\beta$, i.e.\ $\sum_j\lfloor\beta_j/2\rfloor\ge\ell$.
\end{proof}

\subsection{Data}
Let $\Omega\subset\R^d$ be open and $X=\{x_1,\dots,x_K\}\subset\Omega$ distinct nodes. Node
$x_i$ carries symbols $q_{i,1},\dots,q_{i,n_i}$ of degree at most $m$ and values
$y_{i,1},\dots,y_{i,n_i}\in\R$, i.e.\ the interpolation conditions
\begin{equation}\label{eq:data}
  \lambda_{i,s}(f):=\fpz{q_{i,s}}{f}{x_i}=\bigl(q_{i,s}(D)f\bigr)(x_i)=y_{i,s},
  \qquad s=1,\dots,n_i,\ i=1,\dots,K.
\end{equation}
We write $Q_i=\operatorname{span}\{q_{i,1},\dots,q_{i,n_i}\}$ for the space of symbols at
$x_i$. Every $q=\sum_sc_sq_{i,s}\in Q_i$ has a prescribed value
$y_q:=\sum_sc_sy_{i,s}$; we say that the datum $q$ is \emph{reproduced} by a function $u$ if
$\fpz{q}{u}{x_i}=y_q$. Classical Hermite data of order $k$ correspond to
$Q_i=\operatorname{span}\{\xi^\beta:|\beta|\le k\}$; any other choice will be called
Hermite--Birkhoff data. A space of symbols is \emph{D-invariant} if it is closed under
differentiation.

\begin{assumption}\label{ass:main}
\begin{enumerate}[label=(A\arabic*)]
  \item\label{A1} $\alpha\in2\N$ is even, and $w_i(x)=\rho_i(x)\,|x-x_i|^{-\alpha}$ with
        $\rho_i\in C^\infty(\Omega)$, $\rho_i>0$.
  \item\label{A2} For every $i$ the symbols $q_{i,1},\dots,q_{i,n_i}$ are linearly
        independent.
  \item\label{A3} (Unisolvency) If $p\in\Pm$ and $\lambda_{i,s}(p)=0$ for all $i,s$, then
        $p=0$.
\end{enumerate}
\end{assumption}

Since $\fpz{\cdot}{\cdot}{x_i}$ is non-degenerate on $\Pm$ (it is the Fischer pairing after
translation) and $\deg q_{i,s}\le m$, \ref{A2} is equivalent to the linear independence of the
functionals $\lambda_{i,1},\dots,\lambda_{i,n_i}$ on $\Pm$.

\begin{definition}[SWIMLS]\label{def:swimls}
For $x\in\Omega\setminus X$ let
\begin{equation}\label{eq:functional}
  J_x(p)=\sum_{i=1}^Kw_i(x)\sum_{s=1}^{n_i}\bigl(\lambda_{i,s}(p)-y_{i,s}\bigr)^2,
  \qquad p_x:=\argmin_{p\in\Pm}J_x(p),
\end{equation}
and define the interpolant $u(x):=p_x(x)$.
\end{definition}

By \ref{A1} and \ref{A3}, $J_x$ is a strictly convex quadratic on $\Pm$ for every
$x\notin X$, so $p_x$ is unique; it depends smoothly on $x\in\Omega\setminus X$ because the
coefficients of $J_x$ do and its Hessian is positive definite. Hence $u\in
C^\infty(\Omega\setminus X)$. The behavior at the nodes is the subject of the next section.

\begin{remark}\label{rem:rowfactors}
Positive smooth factors for the individual functionals of a node can be included in the local
decomposition: the first block of the Jacobian in the proof of Theorem~\ref{thm:structure}
becomes $2L^*W(x)L$, still invertible, and Theorems~\ref{thm:structure} and~\ref{thm:error} and
Corollary~\ref{cor:exact} carry over, with $(L^*W(x)L)^{-1}$ in place of $(L^*L)^{-1}$ in the
finite expansion. Results that assume a frozen minimizer or pure power weights need their
stated weight hypotheses: in one dimension with $m=2$ and $\alpha=2$, the datum $p'(0)=0$ at $0$
and the data $(p(1),p'(1),p''(1))=(0,1,0)$ at $1$, weighted by the factors $1,e^x,1$, give
$u'(0)=-1/8$: on $p'(0)=0$ the frozen fit is $p=-b+by^2$ with $b=e^x/(2(1+e^x))$, so
$u'(0)=-b'(0)$. Constant factors amount to rescaling the symbols and the data; the results then
apply to the rescaled tuples, but particular cancellations, such as that of
Example~\ref{ex:cancellation}, can change. If some functionals at $x_i$ are \emph{not} given the
singular factor, they must be moved from $Q_i$ to the regular part $B_x$ of the proof, and
$Q_i,N_i$ refer to the singular ones only.
\end{remark}

\section{Main results}\label{sec:main}

This section answers one question: when is a datum $q(D)f(x_i)$ reproduced? The answer comes in
four steps, which follow the one-dimensional picture of Section~\ref{sec:example}.
\begin{enumerate}[label=\arabic*.]
  \item Theorem~\ref{thm:structure} describes the local fit $p_x$ near $x_i$. It splits into a
        part fixed by the data at $x_i$, a part $\nu(x)$ that those data cannot see and that the
        other nodes choose, and a remainder damped by $|x-x_i|^\alpha$.
  \item Theorem~\ref{thm:error} turns this into an exact formula for the error in any datum,
        with one term for each part.
  \item Each term gives a condition for exactness (Section~\ref{sec:exact}): the $\nu$-term
        vanishes if the derivatives of the symbol $q$ are again data at $x_i$ (condition~(i)),
        and the remainder vanishes if $\Delta^{\alpha/2}q=0$ (condition~(ii)). For classical
        Hermite data this gives the rule $\alpha>k$.
  \item Sections~\ref{sec:necessity} and~\ref{sec:role-i} ask how far each condition is
        necessary.
\end{enumerate}

Throughout this section we fix a node $x_i$ and write
\[
  N_i=\{p\in\Pm:\lambda_{i,s}(p)=0,\ s=1,\dots,n_i\}=\{p\in\Pm:\fpz{q}{p}{x_i}=0\ \forall q\in Q_i\}
\]
for the polynomials that the data at $x_i$ do not see.

\subsection{Structure near a node}

\begin{theorem}[Structure near a node]\label{thm:structure}
Let Assumption~\ref{ass:main} hold, fix an inner product on $\Pm$ and let $R=N_i^\perp$. There
are an open neighborhood $U\subset\Omega$ of $x_i$ with $U\cap X=\{x_i\}$, a polynomial
$p_i^*\in R$ with $\lambda_{i,s}(p_i^*)=y_{i,s}$ for all $s$, and $C^\infty$ maps
$\nu:U\to N_i$ and $\sigma:U\to R$ such that
\begin{equation}\label{eq:structure}
  p_x=p_i^*+\nu(x)+|x-x_i|^{\alpha}\,\sigma(x)\qquad\text{for all }x\in U\setminus\{x_i\}.
\end{equation}
More precisely, $\nu(x)=n(x,|x-x_i|^\alpha)$ and $\sigma(x)=s(x,|x-x_i|^\alpha)$ for $C^\infty$
maps $n,s$ defined near $(x_i,0)$, and $Z(x):=n(x,0)$ is the \emph{frozen minimizer}
\begin{equation}\label{eq:frozen}
  Z(x)=\argmin_{n\in N_i}\ B_x(p_i^*+n),\qquad
  B_x(p):=\sum_{j\ne i}\frac{w_j(x)}{\rho_i(x)}\sum_{s=1}^{n_j}\bigl(\lambda_{j,s}(p)-y_{j,s}\bigr)^2 .
\end{equation}
Applying this at every node, $u$ extends to a function in $C^\infty(\Omega)$, with node value
$u(x_i)=\bigl(p_i^*+Z(x_i)\bigr)(x_i)$.
\end{theorem}

\begin{proof}
Write $\Lambda_i:\Pm\to\R^{n_i}$, $p\mapsto(\lambda_{i,s}(p))_s$, and $\Lambda_j$ likewise. By
\ref{A2} $\Lambda_i$ is surjective with kernel $N_i$, so $L:=\Lambda_i|_R:R\to\R^{n_i}$ is
bijective; put $p_i^*:=L^{-1}y_i\in R$. Every $p\in\Pm$ is uniquely $p=p_i^*+r+n$ with $r\in
R$, $n\in N_i$, and then $\Lambda_ip-y_i=Lr$.

Let $U$ be an open neighborhood of $x_i$ containing no other node. For $x\in U\setminus\{x_i\}$
divide $J_x$ by $w_i(x)>0$:
\[
  \frac{J_x(p)}{w_i(x)}=|Lr|^2+t(x)\,B_x(p),\qquad t(x):=|x-x_i|^{\alpha},
\]
with $B_x$ as in~\eqref{eq:frozen}. Since $\alpha$ is even,
$t(x)=\bigl(\sum_k(x_k-x_{i,k})^2\bigr)^{\alpha/2}$ is a polynomial in $x$; and $x\mapsto B_x$
is a $C^\infty$ family of convex quadratics on $U$, because $\rho_i>0$ and the $w_j$, $j\ne i$,
are smooth on $U$. A polynomial $p=p_i^*+r+n$ minimizes $J_x$ if and only if the gradient
vanishes (the problem is convex), that is
\[
  2L^*Lr+t(x)\nabla_RB_x(p)=0,\qquad t(x)\nabla_NB_x(p)=0,
\]
where $\nabla_R,\nabla_N$ denote the components of the gradient in $R$ and $N_i$ and $L^*$ is
the adjoint of $L$. Since $t(x)>0$ for $x\ne x_i$ we may substitute $r=t(x)\,s$ and divide by
$t(x)$, obtaining $F(x,t(x);s,n)=0$ for the map $F:U\times\R\times R\times N_i\to R\times N_i$,
\[
  F(x,t;s,n):=\Bigl(2L^*Ls+\nabla_RB_x(p_i^*+ts+n),\ \nabla_NB_x(p_i^*+ts+n)\Bigr),
\]
which is $C^\infty$ in all variables, including $t$ near $0$.

\emph{The point $(x_i,0)$.} Here $F=0$ reads
\[
  \nabla_NB_{x_i}(p_i^*+n)=0,\qquad s=-(2L^*L)^{-1}\nabla_RB_{x_i}(p_i^*+n).
\] The restriction of $B_x$ to the affine space
$p_i^*+N_i$ is strictly convex for every $x\in U$: its Hessian is the restriction to $N_i$ of
\[
  2\sum_{j\ne i}\frac{w_j(x)}{\rho_i(x)}\Lambda_j^*\Lambda_j ,
\]
with
$w_j(x)>0$ since $x\ne x_j$; and if $n\in N_i$ satisfies $\Lambda_jn=0$ for all $j\ne i$ then
all data functionals vanish on $n$, so $n=0$ by \ref{A3}. Hence there is exactly one solution
$(s_0,n_0)$, and $n_0=Z(x_i)$; more generally, for every $x\in U$ the equation
$F(x,0;s,n)=0$ has the unique solution
\[
  n=Z(x),\qquad s=-(2L^*L)^{-1}\nabla_RB_x\bigl(p_i^*+Z(x)\bigr).
\]

\emph{Implicit function theorem.} At $(x_i,0;s_0,n_0)$ the derivative of $F$ with respect to
$(s,n)$ is block triangular,
\[
  \frac{\partial F}{\partial(s,n)}=
  \begin{pmatrix} 2L^*L & \bigl(\nabla^2B_{x_i}\bigr)_{RN}\\[2pt] 0 & \bigl(\nabla^2B_{x_i}\bigr)_{NN}\end{pmatrix},
\]
because every derivative with respect to $s$ of a $B$-term carries the factor $t=0$. Both
diagonal blocks are invertible ($L$ is injective; the second block is the Hessian above).
By the implicit function theorem there are a neighborhood $U'\times(-\tau_0,\tau_0)$ of
$(x_i,0)$ and a $C^\infty$ map $(x,t)\mapsto(s(x,t),n(x,t))$ with $F(x,t;s(x,t),n(x,t))=0$;
by the uniqueness just shown, $n(x,0)=Z(x)$. Shrinking $U$ to $U'\cap\{t(x)<\tau_0\}$, for
$x\in U\setminus\{x_i\}$ the polynomial $p_i^*+t(x)s(x,t(x))+n(x,t(x))$ satisfies the gradient
equations of the strictly convex function $J_x$, hence it equals $p_x$ (only uniqueness of the
critical point of $J_x$ is used). Setting $\nu(x):=n(x,t(x))\in N_i$ and
$\sigma(x):=s(x,t(x))\in R$ gives~\eqref{eq:structure}; both maps are $C^\infty$ because $t$ is
a polynomial. Finally $u(x)=p_x(x)$ is, by~\eqref{eq:structure}, the restriction to
$U\setminus\{x_i\}$ of the $C^\infty$ function $x\mapsto(p_i^*+\nu(x)+t(x)\sigma(x))(x)$, whose
value at $x_i$ is $(p_i^*+Z(x_i))(x_i)$.
\end{proof}

In words: as $x\to x_i$ the singular weight forces the local fit to match the data at $x_i$.
The part of $p_x$ these data can see converges to $p_i^*$, with an error of order
$|x-x_i|^\alpha$; this is the term $|x-x_i|^\alpha\sigma(x)$. The part they cannot see,
$\nu(x)\in N_i$, is decided by the other nodes: at $x=x_i$ it is the polynomial $Z(x_i)$ that fits
their data best among all polynomials that match the data at $x_i$, but in general it moves
with $x$. Both $\nu$ and $\sigma$ are smooth, and this is what makes $u$ smooth at the nodes.

\begin{remark}\label{rem:bg}
The smoothness of $u$ alone can also be obtained from the Backus--Gilbert form of moving least
squares~\cite{BosSalkauskas1989},~\cite[Proposition~1]{Levin1998}, in which the coefficients of the data minimize
$\sum w_{j}(x)^{-1}a_{j,s}^2$ subject to polynomial reproduction; the singular weights then enter
through the smooth functions $w_j^{-1}=\rho_j^{-1}|x-x_j|^\alpha$. The augmented matrix
$\bigl(\begin{smallmatrix}D&E\\E^{\mathsf T}&0\end{smallmatrix}\bigr)$ of this problem, with
$D=2\operatorname{diag}(w_j^{-1})$, remains invertible at $x=x_i$, given~\ref{A3}, exactly when the data at
$x_i$ are linearly independent on $\Pm$, i.e.\ under~\ref{A2}; for function values this is Levin's
argument~\cite[Proposition~2 and Theorem~3]{Levin1998}. Theorem~\ref{thm:structure} gives
more: the decomposition~\eqref{eq:structure}, on which the error analysis rests.
\end{remark}

\begin{remark}\label{rem:odd}
The decomposition~\eqref{eq:structure} is canonical up to the choice of the complement $R$ of
$N_i$; the node value $u(x_i)$ and all errors below do not depend on it. Evenness of $\alpha$
is used twice: to make $t(x)=|x-x_i|^\alpha$ smooth at $x_i$ (Theorem~\ref{thm:structure}) and
to make it a polynomial, so that Lemma~\ref{lem:fischer} applies
(Theorems~\ref{thm:error}, \ref{thm:expansion} and~\ref{thm:error-frozen}). If the $\rho_i$ are real analytic, the
analytic implicit function theorem shows that $u$ is real analytic. For odd $\alpha$ the function
$t$ is not smooth at $x_i$, our arguments do not apply, and we do not consider this case.
\end{remark}

\subsection{An exact error representation}

\begin{theorem}[Error representation]\label{thm:error}
With the notation of Theorem~\ref{thm:structure}, let $\tau(z):=\sigma(z)(z)$ for $z\in U$
(a $C^\infty$ scalar function). For every symbol $q$,
\begin{equation}\label{eq:error}
  \fpz{q}{u}{x_i}
  =\fpz{q}{p_i^*}{x_i}
  +\sum_{\gamma}\frac{1}{\gamma!}\,D^\gamma\Bigl[x\mapsto\fpz{\partial^\gamma q}{\nu(x)}{x_i}\Bigr](x_i)
  +\fpz{\Delta^{\alpha/2}q}{\tau}{x_i}.
\end{equation}
The $\gamma=0$ term of the middle sum is $\fpz{q}{\nu(x_i)}{x_i}$.
\end{theorem}

\begin{proof}
On $U\times\R^d$ consider the $C^\infty$ function
$\Phi(x,y)=p_i^*(y)+\nu(x)(y)+t(x)\,\sigma(x)(y)=:\Phi_1+\Phi_2+\Phi_3$, which is a
polynomial in $y$ and satisfies $u(z)=\Phi(z,z)$ for all $z\in U$, including $z=x_i$ by the
definition of the extension. By the chain rule along the diagonal,
$D_z^\beta[\Phi(z,z)]=\bigl[(D_x+D_y)^\beta\Phi\bigr](z,z)$, hence
$\fpz{q}{u}{x_i}=\bigl[q(D_x+D_y)\Phi\bigr](x_i,x_i)$. We treat the three parts.

$\Phi_1$ does not depend on $x$, so it contributes $(q(D)p_i^*)(x_i)=\fpz{q}{p_i^*}{x_i}$.

For $\Phi_2$, Lemma~\ref{lem:taylor} with $A=D_x$, $B=D_y$ gives
\[
  q(D_x+D_y)\Phi_2=\sum_\gamma\frac{1}{\gamma!}D_x^\gamma\,(\partial^\gamma q)(D_y)\Phi_2 .
\]
Setting $y=x_i$ commutes with $D_x$, and
$\bigl((\partial^\gamma q)(D_y)\Phi_2\bigr)(x,x_i)=\fpz{\partial^\gamma q}{\nu(x)}{x_i}$; setting $x=x_i$ gives the middle term
of~\eqref{eq:error}.

For $\Phi_3$ we use the diagonal again: its contribution is
$\fpz{q}{t\,\tau}{x_i}=\bigl(q(D)[\,|z-x_i|^\alpha\tau(z)]\bigr)(x_i)$. Translate $x_i$ to $0$
and let $T\tau$ be the Taylor polynomial of $\tau$ at $0$ of degree $\deg q$. Since
$|z|^\alpha(\tau-T\tau)$ vanishes at $0$ to order larger than $\deg q$, it is annihilated by
$q(D)$ at $0$, and by Lemma~\ref{lem:fischer}
\[
  \fp{q}{|z|^\alpha\tau}=\fp{q}{|z|^\alpha T\tau}=\fp{\Delta^{\alpha/2}q}{T\tau}
  =\fp{\Delta^{\alpha/2}q}{\tau},
\]
the last equality because $\deg\Delta^{\alpha/2}q\le\deg q-\alpha\le\deg T\tau$.
\end{proof}

The three terms of~\eqref{eq:error} correspond to the three parts of~\eqref{eq:structure}. The
first is the prescribed value $y_q$ whenever $q\in Q_i$. The second measures the motion of the
invisible part $\nu$; it pairs the derivatives $\partial^\gamma q$ of the symbol with $\nu(x)$,
and every $\partial^\gamma q$ that is itself a datum at $x_i$ drops out, because the data at
$x_i$ do not see $N_i$. The third comes from the damped remainder, and the singularity of the
weight enters only through the operator $\Delta^{\alpha/2}$: for the Fischer pairing,
multiplication by $|z|^\alpha$ is adjoint to $\Delta^{\alpha/2}$ (Lemma~\ref{lem:fischer}).

\subsection{Exact reproduction}\label{sec:exact}

\begin{corollary}[Sufficient condition]\label{cor:exact}
Let Assumption~\ref{ass:main} hold and let $q\in Q_i$. If
\begin{enumerate}[label=(\roman*)]
  \item\label{c1} $\partial^\gamma q\in Q_i$ for every multi-index $\gamma$, and
  \item\label{c2} $\Delta^{\alpha/2}q=0$,
\end{enumerate}
then the datum $q$ is reproduced: $\fpz{q}{u}{x_i}=y_q$. If $Q_i$ is D-invariant, the error is
the linear functional
\begin{equation}\label{eq:dinv-error}
  \fpz{q}{u}{x_i}-y_q=\fpz{\Delta^{\alpha/2}q}{\tau}{x_i},\qquad q\in Q_i .
\end{equation}
\end{corollary}

\begin{proof}
In~\eqref{eq:error}, $\fpz{q}{p_i^*}{x_i}=\sum_sc_s\lambda_{i,s}(p_i^*)=y_q$. By~\ref{c1},
every $\partial^\gamma q$ (including $\gamma=0$) lies in $Q_i$, and $\nu(x)\in N_i$, so
$\fpz{\partial^\gamma q}{\nu(x)}{x_i}=0$ for all $x\in U$: the middle term vanishes. This
proves~\eqref{eq:dinv-error} when $Q_i$ is D-invariant, and the last term vanishes
by~\ref{c2}.
\end{proof}

Condition~\ref{c1} concerns the datum and the data at its own node only; it holds for every
datum when $Q_i$ is D-invariant, the setting of ideal interpolation~\cite{deBoor2005}, which
includes regular multivariate Hermite interpolation~\cite{SauerXu1995}. Condition~\ref{c2} holds whenever $\deg q<\alpha$,
but also, for instance, for every harmonic symbol when $\alpha=2$. By
Remark~\ref{rem:decomposition} it is exactly the condition under which the last term
of~\eqref{eq:error} vanishes for every possible remainder $\tau$. At a D-invariant node,
\eqref{eq:dinv-error} says more: the error is a \emph{linear functional} of the datum, which
only sees $\Delta^{\alpha/2}q$.

\subsection{An exact finite expansion of the error}\label{sec:expansion}

Equation~\eqref{eq:dinv-error} leaves the remainder $\tau$ unspecified. It can be made explicit, and
the expansion terminates. Fix the setting of Theorem~\ref{thm:structure}, put $t(x)=|x-x_i|^\alpha$
and, for $x\in U$,
\[
  \Theta(x):=\sum_{j\ne i}\frac{w_j(x)}{\rho_i(x)}\Lambda_j^*\Lambda_j,\qquad
  b(x):=\sum_{j\ne i}\frac{w_j(x)}{\rho_i(x)}\Lambda_j^*\bigl(y_j-\Lambda_jp_i^*\bigr),
\]
so that $B_x(p_i^*+h)=\langle\Theta h,h\rangle-2\langle b,h\rangle+\mathrm{const}$ for $h\in\Pm$, with $\Lambda_j^*$ the adjoint for the inner product of Theorem~\ref{thm:structure}.
Write $\Theta_{RR},\Theta_{RN},\Theta_{NR},\Theta_{NN}$ for the blocks of $\Theta$ with respect to
$\Pm=R\oplus N_i$ (orthogonal), $b=b_R+b_N$, and
\[
  \Gamma(x):=\Theta_{RR}-\Theta_{RN}\Theta_{NN}^{-1}\Theta_{NR},\qquad
  \zeta(x):=b_R-\Theta_{RN}\Theta_{NN}^{-1}b_N,\qquad M:=(L^*L)^{-1}.
\]
$\Theta_{NN}$ is positive definite on $U$ (proof of
Theorem~\ref{thm:structure}), so $\Gamma$ and $\zeta$ are $C^\infty$ on $U$, and $\Gamma\succeq0$
as a Schur complement of $\Theta\succeq0$. The data of the other nodes enter only through $\Gamma$ and $\zeta$.

\begin{theorem}[Exact finite expansion]\label{thm:expansion}
Under Assumption~\ref{ass:main}, for all $x\in U$,
\begin{equation}\label{eq:sigma}
  \sigma(x)=\bigl(L^*L+t(x)\Gamma(x)\bigr)^{-1}\zeta(x).
\end{equation}
Let $Q_i$ be D-invariant, $q\in Q_i\setminus\{0\}$, $q_k:=\Delta^{k\alpha/2}q$ and $k^*:=\max\{k\ge0:q_k\ne0\}$; since $\deg q_k\le\deg q-k\alpha$, $k^*\le\lfloor\deg q/\alpha\rfloor$.
Then
\begin{equation}\label{eq:finite}
  \fpz{q}{u}{x_i}-y_q=\sum_{k=1}^{k^*}(-1)^{k-1}\fpz{q_k}{\varepsilon_k}{x_i},\qquad
  \varepsilon_k(z):=\bigl(M(\Gamma(z)M)^{k-1}\zeta(z)\bigr)(z),
\end{equation}
the polynomial $M(\Gamma(z)M)^{k-1}\zeta(z)\in R$ evaluated at the point $z$. In particular the datum is reproduced if
$k^*=0$, i.e.\ $\Delta^{\alpha/2}q=0$ (Corollary~\ref{cor:exact}), and for $k^*=1$ the error is
$\fpz{\Delta^{\alpha/2}q}{\varepsilon_1}{x_i}$ with $\varepsilon_1(z)=(M\zeta(z))(z)$.
\end{theorem}

\begin{proof}
In the proof of Theorem~\ref{thm:structure} write $h=ts+n$ with $s\in R$, $n\in N_i$. The gradient
equations $2L^*Ls+\nabla_RB_x(p_i^*+ts+n)=0$ and $\nabla_NB_x(p_i^*+ts+n)=0$ read
$L^*Ls+(\Theta(ts+n)-b)_R=0$ and $(\Theta(ts+n)-b)_N=0$. The second gives
$n=\Theta_{NN}^{-1}(b_N-t\Theta_{NR}s)$; inserting it in the first,
$(L^*L+t\Gamma)s=\zeta$. The matrix $L^*L+t\Gamma$ is positive definite for $t\ge0$, so this is the
unique solution of $F(x,t;s,n)=0$ for every $x\in U$ and $t\ge0$, hence $s(x,t(x))=\sigma(x)$ is given by~\eqref{eq:sigma}.
From the resolvent identity $(A+t\Gamma)^{-1}=A^{-1}-tA^{-1}\Gamma(A+t\Gamma)^{-1}$ with $A=L^*L$ we get,
for every $J\ge0$,
\[
  \sigma=\sum_{k=1}^{J}(-t)^{k-1}M(\Gamma M)^{k-1}\zeta+(-t)^{J}(M\Gamma)^{J}(L^*L+t\Gamma)^{-1}\zeta ,
\]
an identity of $C^\infty$ functions with values in $R$. Evaluating at the diagonal, $\tau=\sum_{k=1}^J(-t)^{k-1}\varepsilon_k+(-t)^J\varrho_J$
with $\varrho_J$ smooth. The argument for $\Phi_3$ in the proof of Theorem~\ref{thm:error} applies to
any smooth scalar function, so $\fpz{r}{t\phi}{x_i}=\fpz{\Delta^{\alpha/2}r}{\phi}{x_i}$ for every symbol $r$ and smooth $\phi$, and by iteration
$\fpz{r}{t^k\phi}{x_i}=\fpz{\Delta^{k\alpha/2}r}{\phi}{x_i}$. Hence
$\fpz{\Delta^{\alpha/2}q}{\tau}{x_i}=\sum_{k=1}^J(-1)^{k-1}\fpz{q_k}{\varepsilon_k}{x_i}+(-1)^J\fpz{q_{J+1}}{\varrho_J}{x_i}$.
Take $J=k^*$; then $q_{J+1}=0$, and~\eqref{eq:dinv-error} gives~\eqref{eq:finite}.
\end{proof}

For two nodes with $\rho\equiv1$ and $k^*=1$, \eqref{eq:finite} is the error identity derived in the proof of Proposition~\ref{prop:twonodes} below (there $\Theta=cB$, $\Gamma=cC$, $\zeta=cCh$, $M=A^{-1}$); that proof adds the non-vanishing of the resulting functional. The theorem shows how the other nodes enter in general: only through the positive semidefinite matrix $\Gamma(x)$ and the vector $\zeta(x)$, i.e.\ through a Schur
complement over the part $N_i$ of the polynomial space that the data at $x_i$ do not see. Every term of~\eqref{eq:finite} pairs one iterated Laplacian $\Delta^{k\alpha/2}q$ with an explicit smooth scalar function $\varepsilon_k$, the restriction to the diagonal of a polynomial-valued map built from $M$, $\Gamma$ and $\zeta$; this is why only the iterated Laplacians of the datum enter the error.
D-invariance is used only through~\eqref{eq:dinv-error}: for every symbol $q$, with $q_k$ and $k^*$ as above, the last term of~\eqref{eq:error} has the same expansion, $\fpz{\Delta^{\alpha/2}q}{\tau}{x_i}=\sum_{k=1}^{k^*}(-1)^{k-1}\fpz{q_k}{\varepsilon_k}{x_i}$.
If moreover $\partial^\gamma q_k\in Q_i$ for every multi-index $\gamma$ (including $\gamma=0$) and every $k\ge1$, for instance if $Q_i$ is D-invariant and $q\in Q_i$, each term $\fpz{q_k}{\varepsilon_k}{x_i}$ is independent of the inner product chosen in Theorem~\ref{thm:structure}: changing it replaces $s(x,t)$ by its projection onto the new complement along $N_i$, which changes $\varepsilon_k$ by the diagonal restriction of an $N_i$-valued map, and such a function is annihilated by every such $q_k$, as in the proof of Corollary~\ref{cor:exact}. Without this closure the individual terms can depend on that choice (for instance with $d=1$, $m=3$, $\alpha=2$, $Q_i=\operatorname{span}\{\xi,\xi^3\}$ and $q=\xi^3$, in exact arithmetic).

\begin{corollary}[Hermite data]\label{cor:hermite}
Let $x_i$ carry classical Hermite data of order $k\le m$, i.e.\
$Q_i=\operatorname{span}\{\xi^\beta:|\beta|\le k\}$. Then every $q\in Q_i$ with
$\Delta^{\alpha/2}q=0$ is reproduced. In particular:
\begin{enumerate}[label=(\alph*)]
  \item the derivative datum $D^\beta f(x_i)$ is reproduced whenever
        $\sum_j\lfloor\beta_j/2\rfloor<\alpha/2$;
  \item all data at $x_i$ are reproduced if $\alpha>k$, i.e.\ for $\alpha=k+1$ when $k$ is odd
        and $\alpha=k+2$ when $k$ is even;
  \item for $\alpha=2$ the monomial data covered by~(a) are exactly the multilinear ones
        ($\beta_j\le1$ for all $j$, e.g.\ $\partial_x\partial_y$,
        $\partial_x\partial_y\partial_z$), whatever their order.
\end{enumerate}
\end{corollary}

\begin{proof}
$Q_i$ is D-invariant, so Corollary~\ref{cor:exact} applies; (a) and (c) are
Lemma~\ref{lem:harmonic-monomial} with $\ell=\alpha/2$, and (b) follows from
$\deg q\le k<\alpha$.
\end{proof}

\begin{example}\label{ex:hermite2d}
In two dimensions, let $x_i$ carry $f,\partial_xf,\partial_yf,\partial_x^2f,\partial_x\partial_yf,
\partial_y^2f$ ($k=2$). For $\alpha=4$ all six data are reproduced. For $\alpha=2$, the symbols
$1,\xi_1,\xi_2,\xi_1\xi_2$ are harmonic, so the value, the gradient and the mixed derivative
are reproduced. For $\partial_x^2f$ and $\partial_y^2f$ condition~\ref{c2} fails, and
by~\eqref{eq:dinv-error} both have the same error $\fpz{2}{\tau}{x_i}=2\tau(x_i)$. This common
error may be non-zero: under the additional hypothesis of Proposition~\ref{prop:necessity} it is
non-zero for all data at the other nodes outside an affine hyperplane. In any case their
difference $\partial_x^2f-\partial_y^2f$ is reproduced. With third derivatives ($k=3$, $\alpha=2$) the
same argument gives, e.g., that the error in $\partial_x^3f$ is three times the error in
$\partial_x\partial_y^2f$, since $\Delta\xi_1^3=6\xi_1=3\,\Delta(\xi_1\xi_2^2)$.
\end{example}

\begin{example}\label{ex:harmonic}
Data given by harmonic symbols are reproduced with the smallest exponent $\alpha=2$, whatever
their order, as soon as the symbol space at each node is D-invariant, since derivatives of
harmonic polynomials are harmonic. Toan, Mai, Long and Manh~\cite[Theorem~4.1]{ToanMaiLongManh2026}
construct regular interpolation schemes of degree $\mu\ge2$ from such data only, for any distinct
nodes: the $k$-th node carries
every harmonic symbol of degree at most $\mu-2k+2$, for $k=1,\dots,\lfloor \mu/2\rfloor+1$, and the
total number of data equals $\dim\Pi_\mu$. If SWIMLS is used with exactly these data and $m=\mu$,
it returns the polynomial interpolant, and every datum is reproduced trivially, for every
$\alpha$. The example becomes informative with more data than $\dim\Pi_m$, for instance more nodes carrying such harmonic patterns: then, with $\alpha=2$, every datum is reproduced
by Corollary~\ref{cor:exact}, while non-harmonic data are in general not reproduced at
$\alpha=2$.
Section~\ref{sec:hermite-num} checks a node with all harmonic symbols of degree at most $3$.
\end{example}

Corollary~\ref{cor:hermite}(b) proves the conjecture of~\cite[\S3]{KomargodskiLevin2006} that
$\alpha=2k$ suffices for data up to order $k$ (they also observed that $\alpha=2$ fails and
$\alpha=4$ works for $k=2$). Their conjecture refers to ``an appropriate definition of the
inner product'', which they do not specify; we read it as the same singular weight for all data
at a node, as in their one-dimensional construction. For $k\ge3$ Corollary~\ref{cor:hermite}(b) is a strict improvement, e.g.\ $\alpha=4$ suffices
for $k=3$. For Shepard--Taylor interpolation, where the local polynomials are fixed Taylor
polynomials, the analogous condition is that the exponent exceeds the order of the
data~\cite{Farwig1986}, and similarly for Birkhoff-type Shepard
operators~\cite[Thm.~3.2]{DellAccioDiTommasoSurvey}. The finer condition $\Delta^{\alpha/2}q=0$ is
not specific to fitting: for Shepard--Taylor interpolation with an even exponent $\alpha$, the
interpolant near $x_i$ is the Taylor polynomial at $x_i$ plus $|x-x_i|^\alpha$ times a smooth
function, and the argument of Theorem~\ref{thm:error} applies verbatim. What fitting adds is the
part $\nu$ of the local polynomial that the data at $x_i$ do not see, and with it
condition~(i).

\subsection{Is condition (ii) necessary?}\label{sec:necessity}
The next result shows that condition~\ref{c2} cannot be dropped, at least for data with
$\Delta^{\alpha/2}q$ constant (for instance of degree $\alpha$), and with it that
Corollary~\ref{cor:hermite}(b) is sharp.

\begin{proposition}[Necessity of \ref{c2}, leading order]\label{prop:necessity}
In addition to Assumption~\ref{ass:main}, assume that the data at the nodes other than $x_i$
are unisolvent on $\Pm$ by themselves. Let $q\in Q_i$ satisfy~\ref{c1}, and let
$\Delta^{\alpha/2}q$ be a non-zero constant (for instance, $\deg q=\alpha$ and
$\Delta^{\alpha/2}q\ne0$; terms of $q$ of higher degree are allowed). Then, for every choice of the data at $x_i$, the datum $q$ is
reproduced only if the data at the other nodes lie in a fixed affine hyperplane.
\end{proposition}

\begin{proof}
By~\ref{c1} the middle term of~\eqref{eq:error} vanishes, and $\Delta^{\alpha/2}q=c$ is a
non-zero constant by hypothesis, so the error is $c\,\tau(x_i)=c\,\sigma(x_i)(x_i)=c\,s_0(x_i)$ with $s_0$
from the proof of Theorem~\ref{thm:structure}. The error is an affine function of the data at
the other nodes (with $y_i$ fixed); it vanishes for the data $y_j=\Lambda_jp_i^*$, so it
suffices to exhibit data for which it does not.

The constant $c=\Delta^{\alpha/2}q$ is a linear combination of derivatives $\partial^\gamma q$
with $|\gamma|=\alpha$, which lie in $Q_i$ by~\ref{c1}, so $1\in Q_i$: point evaluation $\ell(p)=p(x_i)$ is a datum at
$x_i$. It vanishes on $N_i$ and is non-zero on $\Pm$, hence non-zero on $R$.

Choose $y_j=\Lambda_j(p_i^*+v)$, $j\ne i$, for some $v\in\Pm$. Then
$B_{x_i}(p)=\langle \Theta(p-p_i^*-v),p-p_i^*-v\rangle$ with
$\Theta=\sum_{j\ne i}\frac{w_j(x_i)}{\rho_i(x_i)}\Lambda_j^*\Lambda_j$, which is positive definite on
$\Pm$ by the additional assumption. The minimizer $n_0$ over $N_i$ is characterized by
$\Theta(n_0-v)\perp N_i$, i.e.\ $\Theta(n_0-v)\in R$, so $\nabla_RB_{x_i}(p_i^*+n_0)=2\Theta(n_0-v)$ and
$s_0=(L^*L)^{-1}\Theta w$ with $w=v-n_0$. As $v$ ranges over $\Pm$, $w$ ranges over the
$\Theta$-orthogonal complement $W=\{w:\Theta w\in R\}$ of $N_i$, so $\Theta w$ ranges over all of $R$ and
$s_0$ over all of $R$. Choosing $v$ with $\ell(s_0)\ne0$ completes the proof.
\end{proof}

\begin{remark}\label{rem:necessity-hyp}
The extra hypothesis is used only to make the Schur complement
$\Theta_{RR}-\Theta_{RN}\Theta_{NN}^{-1}\Theta_{NR}$ of $\Theta$, with respect to $\Pm=R\oplus N_i$, injective; $\Theta_{NN}$ is
invertible by~\ref{A3} alone. It cannot simply be dropped. With $d=1$, $m=3$, $\alpha=2$, the
data $f,f',f''$ at $0$ and a single value $f(1)$, the data are unisolvent and exactly $\dim\Pi_3$
in number, so $u$ is the cubic interpolant and $f''(0)$ is reproduced, although
$\Delta\xi^2=2\ne0$; here the Schur complement vanishes.
\end{remark}

\begin{corollary}[Sharpness]\label{cor:sharp}
Under the hypotheses of Proposition~\ref{prop:necessity} on the other nodes, let $x_i$ carry
classical Hermite data of order $k\le m$. If $\alpha\le k$, the datum $\partial_1^\alpha f(x_i)$
is not reproduced for data at the other nodes outside an affine hyperplane. Hence $\alpha>k$ is
the exact condition for all Hermite data of order $k$ to be reproduced for all data values.
\end{corollary}

\begin{proof}
$q=\xi_1^\alpha\in Q_i$ satisfies~\ref{c1} by D-invariance, $\deg q=\alpha$ and
$\Delta^{\alpha/2}\xi_1^\alpha=\alpha!\ne0$.
\end{proof}

\subsection{When is condition (i) needed?}\label{sec:role-i}

When~\ref{c1} fails, the middle term of~\eqref{eq:error} involves derivatives of $\nu$, that is,
it depends on how the fit to the \emph{other} nodes moves as $x$ approaches $x_i$. The cleanest
way to see this is to separate from $\nu$ its value at $t=0$, the frozen minimizer $Z(x)=n(x,0)$
of~\eqref{eq:frozen}. Since $n$ is smooth,
\[
  \nu(x)=n(x,t(x))=Z(x)+t(x)\,g(x),\qquad g(x):=\int_0^1\partial_tn\bigl(x,\theta t(x)\bigr)\,d\theta,
\]
with $g\colon U\to N_i$ smooth, and the part $t\,g$ can be moved into the remainder.

\begin{theorem}[Error representation, frozen form]\label{thm:error-frozen}
With the notation of Theorem~\ref{thm:structure}, let $\eta(z):=\bigl(g(z)+\sigma(z)\bigr)(z)$ for
$z\in U$. For every symbol $q$,
\begin{equation}\label{eq:error-frozen}
  \fpz{q}{u}{x_i}
  =\fpz{q}{p_i^*}{x_i}
  +\sum_{\gamma}\frac{1}{\gamma!}\,D^\gamma\Bigl[x\mapsto\fpz{\partial^\gamma q}{Z(x)}{x_i}\Bigr](x_i)
  +\fpz{\Delta^{\alpha/2}q}{\eta}{x_i}.
\end{equation}
\end{theorem}

\begin{proof}
Repeat the proof of Theorem~\ref{thm:error} with
$\Phi(x,y)=p_i^*(y)+Z(x)(y)+t(x)\bigl(g(x)+\sigma(x)\bigr)(y)$, which is the same function: the
second part now involves $Z$ in place of $\nu$, and the third part is $t(x)$ times a smooth
function of $(x,y)$, polynomial in $y$, whose restriction to the diagonal is $\eta$.
\end{proof}

For $q\in Q_i$ the first term of~\eqref{eq:error-frozen} is $y_q$ and the term with $\gamma=0$ in
the sum vanishes, since $Z(x_i)\in N_i$. The error in a datum is therefore the sum of two
contributions: the motion of the frozen minimizer, which pairs the derivatives of $Z$ with
those derivatives of $q$ that are not data at $x_i$, and the remainder, which only sees
$\Delta^{\alpha/2}q$. If the frozen minimizer does not move, only the second is left.

\begin{theorem}[Frozen minimizer]\label{thm:frozen}
Let Assumption~\ref{ass:main} hold and suppose that the frozen minimizer $Z$
of~\eqref{eq:frozen} is constant near $x_i$. Then every $q\in Q_i$ satisfies
\begin{equation}\label{eq:frozen-error}
  \fpz{q}{u}{x_i}-y_q=\fpz{\Delta^{\alpha/2}q}{\eta}{x_i}.
\end{equation}
In particular every $q\in Q_i$ with $\Delta^{\alpha/2}q=0$ is reproduced, whatever its degree and
whether or not~\ref{c1} holds.
\end{theorem}

\begin{proof}
In~\eqref{eq:error-frozen}, the terms with $\gamma\ne0$ vanish because $Z$ is constant, and the
term with $\gamma=0$ vanishes because $q\in Q_i$ and $Z(x_i)\in N_i$.
\end{proof}

\begin{corollary}\label{cor:frozen-cases}
The frozen minimizer is constant near $x_i$, and hence Theorem~\ref{thm:frozen} applies, in each
of the following cases:
\begin{enumerate}[label=(\alph*)]
  \item \emph{single scale:} $w_j(x)/\rho_i(x)=c(x)\kappa_j$ near $x_i$ for all $j\ne i$, with a
        positive function $c$ and constants $\kappa_j>0$; this includes the case of a single
        other node ($K=2$), weights whose germs at $x_i$ are proportional, and weights that are
        constant near $x_i$ for all $j\ne i$;
  \item \emph{interpolatory restriction:} the functionals $\lambda_{j,s}$, $j\ne i$, that do not
        vanish identically on $N_i$ restrict to a basis of the dual of $N_i$ (so that the frozen
        problem can fit them exactly whatever the weights).
\end{enumerate}
\end{corollary}

\begin{proof}
(a) $B_x=c(x)\hat B$ with $\hat B$ independent of $x$, and the minimizer of $c(x)\hat B$ over
$p_i^*+N_i$ does not depend on $c(x)>0$. (b) The frozen objective is a positively weighted sum
of squared residuals of functionals that are either constant on $p_i^*+N_i$ or, by assumption,
can be made zero simultaneously by exactly one $n\in N_i$, which is then the minimizer for
every choice of positive weights.
\end{proof}

\begin{example}
These cases are not exotic: for two nodes, gradient data at $x_i$ without a function value are
reproduced for $\alpha\ge2$; in one dimension with $m=1$, the data $f'(0)$, $f(1)$, $f'(5/2)$
are all reproduced (case (b): only $f(1)$ sees the constants, which form $N_i$ at the slope
nodes). An added node can destroy this structure and lead to non-reproduction
(Section~\ref{sec:numerics}).
\end{example}

In general the frozen minimizer moves. When condition~\ref{c1} fails only at first order, the
error is then given explicitly by the following result.

\begin{proposition}[First-order error]\label{prop:firstorder}
Let Assumption~\ref{ass:main} hold and let $q\in Q_i$ with $\Delta^{\alpha/2}q=0$ (for instance
$\deg q<\alpha$), such that $\partial^\gamma q\in Q_i$ for all $|\gamma|\ge2$. Then
\begin{equation}\label{eq:firstorder}
  \fpz{q}{u}{x_i}-y_q=\sum_{j=1}^d\fpz{\partial_jq}{\partial_{x_j}Z(x_i)}{x_i},\qquad
  \partial_{x_j}Z(x_i)=-H^{-1}\,\partial_{x_j}\bigl[\nabla_NB_x\bigr](p_i^*+Z(x_i))\Big|_{x=x_i},
\end{equation}
where $H$ is the Hessian of $B_{x_i}$ restricted to $N_i$.
\end{proposition}

\begin{proof}
In~\eqref{eq:error-frozen} the last term vanishes because $\Delta^{\alpha/2}q=0$, the term with
$\gamma=0$ because $q\in Q_i$, and the terms with $|\gamma|\ge2$ because $\partial^\gamma q\in Q_i$
and $Z(x)\in N_i$ for all $x$. Differentiating $\nabla_NB_x(p_i^*+Z(x))=0$ gives the formula for
$\partial_{x_j}Z$.
\end{proof}

The right-hand side of~\eqref{eq:firstorder} is an explicit linear functional of the data. It
vanishes in the cases of Corollary~\ref{cor:frozen-cases} and for symmetric configurations,
e.g.\ for $q=\xi_1$ when $\partial_{x_1}(w_j/\rho_i)(x_i)=0$ for all $j\ne i$, but it is non-zero
in the explicit examples of Section~\ref{sec:birkhoff}. For pure power weights, a dichotomy
makes ``generic'' precise.

\begin{proposition}[Dichotomy]\label{prop:dichotomy}
Let $\rho_j\equiv1$ for all $j$, and fix $d$, $m$, $\alpha$, the number $K$ of nodes, the tuples
of symbols $(q_{j,1},\dots,q_{j,n_j})$ at every node $j$, a node index $i$ and a datum
$q\in Q_i$. Let $\mathcal A\subset(\R^d)^K$ be
the set of node positions for which~\ref{A3} holds. Then either $q$ is reproduced for all node
positions in $\mathcal A$ and all data, or there is a proper algebraic subset $\mathcal Z$ such that
for all node positions in $\mathcal A\setminus\mathcal Z$ the error $\fpz{q}{u}{x_i}-y_q$ is a
non-zero linear functional of the data, so that $q$ is reproduced only for data in a hyperplane.
\end{proposition}

\begin{proof}
Write polynomials in the variable $y-x_i$, so that $\Lambda_i$, $N_i$ and $R$ do not depend on
the node positions. With $\rho\equiv1$ and $\alpha$ even, every weight $w_j(x)/w_i(x)$ is a
rational function of $x$ and the node positions, so the map $F$ in the proof of
Theorem~\ref{thm:structure} is rational in $(x,t)$, the node positions and the data, and linear
in the data. The derivatives at $(x_i,0)$ of the implicit solution $(s,n)$ are obtained by
differentiating $F=0$; they are polynomials in derivatives of $F$ divided by powers of the
Jacobian determinant, hence rational in the node positions and linear in the data. By
Theorem~\ref{thm:error} the error is a finite linear combination of such derivatives (those of
$\nu=n(\cdot,t(\cdot))$ and $\tau=s(\cdot,t(\cdot))(\cdot)$, with $t$ a polynomial). Its
coefficients are therefore rational functions on $\mathcal A$, the complement of an algebraic
set. Either all of them vanish identically, or one of them, $c$, does not, and then
$\mathcal Z=\{c=0\}$ is a proper algebraic subset outside which the error functional is non-zero.
\end{proof}

The \emph{data pattern} in Proposition~\ref{prop:dichotomy} consists of the tuples of symbols, not
only of their spans $Q_j$: the functional~\eqref{eq:functional} sums the squared residuals of the
individual functionals, so a change of basis in $Q_j$ by a matrix that is not orthogonal
changes the Euclidean norm of the vector of residuals at $x_j$, hence the fit and, in general,
the error.
Example~\ref{ex:cancellation} below shows this.

For two nodes the second alternative can be verified directly, for all data with
$\Delta^\alpha q=0$, in particular for data of degree less than $2\alpha$.

\begin{proposition}[Two nodes]\label{prop:twonodes}
Let $K=2$, $\rho_1=\rho_2\equiv1$, let $Q_i$ be D-invariant, let the data at the other node $x_j$
be unisolvent on $\Pm$ by themselves, and let $q\in Q_i$ with $\Delta^{\alpha/2}q\ne0$ and
$\Delta^\alpha q=0$ (for instance $\Delta^{\alpha/2}q\ne0$ and $\deg q<2\alpha$). Then, for every position of the two nodes, the error $\fpz{q}{u}{x_i}-y_q$ is a
non-zero linear functional of the data.
\end{proposition}

\begin{proof}
Translate $x_i$ to $0$ and write $a=x_j$, $s(z)=|z|^\alpha$, $c(z)=|z-a|^{-\alpha}$; fix an inner
product on $\Pm$, and let $N=N_i$, $R=N^\perp$. Take the data $y_i=0$ and $y_j=\Lambda_jh$ for
some $h\in R$. For $z\ne0$ near $0$, $p_z$ minimizes
$|\Lambda_ip|^2+s(z)c(z)\,|\Lambda_j(p-h)|^2$. Let $A=(\Lambda_i^*\Lambda_i)|_R$, which is positive
definite on $R$, and $B=\Lambda_j^*\Lambda_j$, positive definite on $\Pm$ by hypothesis, with
blocks $B_{RR},B_{RN},B_{NR},B_{NN}$; put $G=B_{NN}^{-1}B_{NR}$ and let
$C=B_{RR}-B_{RN}G$ be the Schur complement, also positive definite. Eliminating the $N$-component
from the normal equations gives
\[
  p_z=Gh+P\rho(z),\qquad P\rho:=\rho-G\rho,\qquad
  \rho(z)=s(z)c(z)\bigl(A+s(z)c(z)C\bigr)^{-1}Ch .
\]
Hence $u(z)=(Gh)(z)+s(z)c(z)\,g_0(z)+s(z)^2\psi(z)$, with the polynomial $g_0=PA^{-1}Ch$ and a
smooth function $\psi$. Now $q(D)(Gh)(0)=0$, since $Gh\in N$ and $q\in Q_i$; and by
Lemma~\ref{lem:fischer}, as in the proof of Theorem~\ref{thm:error},
$q(D)[s^2\psi](0)=(\Delta^\alpha q)(D)\psi(0)=0$ because $\Delta^\alpha q=0$. With
$r=\Delta^{\alpha/2}q$, therefore,
\[
  \fpz{q}{u}{0}-y_q=\varphi(g_0),\qquad \varphi(g):=r(D)(c\,g)(0).
\]
The functional $\varphi$ vanishes on $N$: by the Leibniz rule,
\[
  \varphi(g)=\sum_\gamma\frac1{\gamma!}(D^\gamma c)(0)\,(\partial^\gamma r)(D)g(0),
\]
and every
$\partial^\gamma r$ lies in $Q_i$ because $Q_i$ is D-invariant. It does not vanish on $\Pm$: if
$g$ is the Taylor polynomial of degree $m$ of $r/c$ at $0$ (note $c(0)\ne0$), then
$cg=r+O(|z|^{m+1})$ and $\varphi(g)=\fp{r}{r}>0$. Finally, as $h$ ranges over $R$, $g_0$ ranges
over $W=P(R)$, and $\Pm=W\oplus N$. So $\varphi$ does not vanish on $W$, and some $h$ gives a
non-zero error.
\end{proof}

In one dimension $\Delta^\alpha q=0$ means $\deg q<2\alpha$, but for $d\ge2$
Proposition~\ref{prop:twonodes} covers symbols of every degree: if $H$ is a homogeneous harmonic
polynomial of degree $k\ge0$ (there are such $H$ of every degree when $d\ge2$), then
$q=|\xi|^\alpha H$ satisfies $\Delta^{\alpha/2}q=cH$ with
$c=\prod_{j=1}^{\alpha/2}2j(2j+2k+d-2)>0$, and hence $\Delta^\alpha q=c\,\Delta^{\alpha/2}H=0$.
For instance, with $d=2$, $\alpha=2$, $m=4$, Hermite data of order $4$ (the derivatives $D^\beta f$, $|\beta|\le4$, not normalized) at $0$ and at $(1,0)$, and
$q=\xi_1^4-\xi_2^4=|\xi|^2(\xi_1^2-\xi_2^2)$, zero data at $0$ and the data of the constant $1$ at
$(1,0)$ give the error $150$ in exact arithmetic (script \texttt{code/proofs/twonode\_2d\_check.py}).

When $\Delta^\alpha q\ne0$ the conclusion of Proposition~\ref{prop:twonodes} can fail at special
positions, even with two nodes and D-invariant data at $x_i$.

\begin{example}\label{ex:cancellation}
Let $d=1$, $m=4$, $\alpha=2$, $\rho_1=\rho_2\equiv1$, and let the nodes be $0$ and $a\ne0$. At $0$
prescribe the normalized jets $f^{(j)}(0)/j!$, $j\le4$. At $a$, write $L_j(p)=p^{(j)}(a-1)/j!$ for
$p\in\Pi_4$; by Taylor's formula $L_j$ is the datum $\ell_j(D)f(a)$ with the symbol
$\ell_j(\xi)=\frac{\xi^j}{j!}\sum_{k\le4-j}\frac{(-\xi)^k}{k!}$, and we prescribe the tuple
\[
  \bigl(L_0+L_1,\ L_0+L_1+L_2,\ L_0,\ L_3,\ L_4\bigr),
\]
which is unisolvent on $\Pi_4$. Take $q=\xi^4$, for which $\Delta q=12\xi^2\ne0$ and
$\Delta^2q=24\ne0$. For $a=1$ the datum $f^{(4)}(0)$ is reproduced for all data. Indeed,
subtracting the polynomial with the prescribed jets at $0$ (which SWIMLS reproduces), we may
assume zero data at $0$ and data $\Lambda_2h$ at $x_2=a$ for some $h\in\Pi_4$. In the notation
of the proof of Proposition~\ref{prop:twonodes}, $N_1=\{0\}$, and in the monomial basis
the jets at $0$ have Gram matrix $I$, and for $a=1$ the functionals $L_j$ are the coefficients
$p\mapsto p_j$, so the Gram matrix $B$ of the tuple has first row $(3,2,1,0,0)$. With
$s(x)c(x)=x^2/(x-1)^2=x^2(1+2x+3x^2)+O(x^5)$, the coefficient vector of the local fit is
\[
  p_x=\bigl(I+s(x)c(x)B\bigr)^{-1}s(x)c(x)Bh
  =x^2(1+2x+3x^2)\,g-x^4Bg+O(x^5),\qquad g:=Bh,
\]
and the coefficient of $x^4$ in $u(x)=\sum_j(p_x)_jx^j$ is
$g_2+2g_1+3g_0-(Bg)_0=0$, by the first row of $B$. For $a=2$, with zero data at $0$ and the data
of $h=1$ at $a$, the same computation in exact arithmetic gives $u^{(4)}(0)=-705$; for general
$a$ and these data the error is
$-24(a-1)(9a^7-15a^6+10a^5-8a^4+13a^3-5a^2+2a-2)/a^4$. With the plain tuple
$(L_0,\dots,L_4)$ at $a=1$, which has the same span, the error for the data of $h=1$ is $48$. (Script
\texttt{code/proofs/exact\_1d\_examples.py}.) So the exceptional set $\mathcal Z$ of
Proposition~\ref{prop:dichotomy} can be non-empty, and it depends on the tuples of symbols,
not only on their spans.
\end{example}

\begin{conjecture}\label{conj:char}
Let $\rho_j\equiv1$ for all $j$, fix the tuples of symbols at all nodes as in
Proposition~\ref{prop:dichotomy}, let $Q_i$ be D-invariant, let the symbols $q_{i,1},\dots,q_{i,n_i}$ at $x_i$ be homogeneous
polynomials, let the data at the nodes other than
$x_i$ be unisolvent on $\Pm$ by themselves, and let $q\in Q_i$ with $\Delta^{\alpha/2}q\ne0$. Then
the second alternative of Proposition~\ref{prop:dichotomy} holds: $q$ is not reproduced, for
data outside a hyperplane, for node positions outside a proper algebraic subset.
\end{conjecture}

\begin{remark}\label{rem:conj}
The homogeneity of the symbols at $x_i$ cannot be dropped: Example~\ref{ex:counterhomog} below
gives a tuple with $Q_i=\Pm$, whose symbols are not homogeneous, for which the conclusion fails.
The other nodes can be taken to carry function values only. The conjecture for
arbitrary tuples at $x_i$ is therefore false. The results proved in this paper
(Propositions~\ref{prop:necessity} and~\ref{prop:twonodes}) concern every tuple and are not affected.
By Proposition~\ref{prop:dichotomy} it suffices to find, for each data pattern (the tuples of
symbols) and each $q$, one node configuration where the error is non-zero.
Proposition~\ref{prop:necessity} proves the conjecture when $\Delta^{\alpha/2}q$ is a non-zero
constant, in particular for $\deg q=\alpha$, and Proposition~\ref{prop:twonodes} for two nodes and
$\Delta^\alpha q=0$, in particular for $\deg q<2\alpha$, at every node position.
Example~\ref{ex:cancellation} shows that beyond these cases exact cancellation can occur at special
positions, so the exceptional set in the conjecture cannot be removed. There is also evidence for
the conjecture in the open cases. With $d=1$, $m=4$, $\alpha=2$, nodes $0,1,2$, the data
$f,f',\dots,f^{(4)}$ at $0$, $f,f',f''$ at $1$ and $f,f'$ at $2$ (the other nodes are unisolvent
on $\Pi_4$ jointly, by Hermite interpolation, but neither is by itself), zero data at $0$ and the
data of the constant $1$ at $1$ and $2$, exact rational arithmetic gives $u^{(4)}(0)=623/24\ne0$
(script \texttt{code/proofs/exact\_1d\_examples.py}). By Proposition~\ref{prop:dichotomy}, the
datum $f^{(4)}(0)$, with $\deg q=2\alpha$, is therefore not reproduced for generic positions of
these three nodes. The open cases are three or more nodes, where the weights of the other nodes
are no longer proportional and the frozen minimizer moves, and two nodes with
$\Delta^\alpha q\ne0$. The conjecture concerns condition~(ii) only: $Q_i$ is D-invariant, so
condition~(i) holds. For data that violate~(i), the configurations of
Corollary~\ref{cor:frozen-cases} and the symmetric ones show that both alternatives of the
dichotomy occur; characterizing them beyond~\eqref{eq:firstorder} is open.

The numerical experiments are not tests of the conjecture in the strict sense. Those of
Section~\ref{sec:hermite-num} use compactly supported weights, so $\rho_j\not\equiv1$, and only
illustrate the behavior that the conjecture predicts for pure powers. The experiment with two
nodes carrying Hermite data of order $3$ at $\alpha=2$ (Section~\ref{sec:frozen-num}) uses pure
powers, but there $\deg q\le3<2\alpha$, so it checks Proposition~\ref{prop:twonodes}.
\end{remark}

\begin{example}\label{ex:counterhomog}
Let $d=6$, $m=6$, $\alpha=4$, $\rho_j\equiv1$ and $q(\xi)=|\xi|^6$, so that
$\Delta^{2}q=1920|\xi|^2\ne0$ and $\Delta^4q=0$. Take the basis of $\Pm=\Pi_6(\mathbb R^6)$ consisting of
$\phi_0=1-\tfrac23|x|^2$, $\phi_j=x_j\bigl(1-\tfrac{11}{12}|x|^2\bigr)$ $(1\le j\le6)$ and all
monomials $x^\beta$ with $2\le|\beta|\le6$, and let the tuple at $x_i=0$ consist of the symbols
$q_{i,\mu}$ with $q_{i,\mu}(D)p(0)=c_\mu$, the coefficient of $\phi_\mu$ in $p$ (for instance the symbol dual to
$x_j^2$ is $\xi_j^2/2+\tfrac23$, which is not homogeneous). It is a basis of $\Pm$, so $Q_i=\Pm$ is
D-invariant and condition~(i) holds. Take any number of further nodes, each with the single symbol $1$
(function values), at any distinct positions $x_j\ne x_i$; if at least $924$ of them are in general position, they
are unisolvent on $\Pm$ by themselves. Then $q$ is reproduced for every data vector and every such configuration.

Indeed, with zero data at $x_i$ (the general case follows by subtracting the polynomial with the
given central coefficients), put $a_j=x_j-x_i$, $t(x)=|x|^4$, $w_j(x)=|x-a_j|^{-4}$,
$v(a)=(\phi_\mu(a))_\mu$ and $\mathcal P(x,a)=\sum_\mu\phi_\mu(x)\phi_\mu(a)$.
Then $N_i=\{0\}$, $p_i^*=0$ and, for the inner product in which $(\phi_\mu)$ is orthonormal, $L^*L=I$ and
$\zeta(z)=\sum_jw_j(z)y_j\mathcal P(\cdot,a_j)$. Since $\Delta^4q=0$, Theorem~\ref{thm:expansion} applies with $k^*=1$ and
$\varepsilon_1(z)=\sum_jy_jw_j(z)\mathcal P(z,a_j)$, so $q(D)u(0)=1920\,\Delta\varepsilon_1(0)
=1920\sum_jy_j\,\Delta_x[w_j\mathcal P(\cdot,a_j)](0)$.
With $A=|a|^2$ one has
$\mathcal P(0,a)=1-\tfrac23A$, $\nabla_x\mathcal P(0,a)=a(1-\tfrac{11}{12}A)$, $\Delta_x\mathcal P(0,a)=-8+\tfrac{22}3A$; moreover
$|x-a|^{-4}$ is harmonic in $\mathbb R^6$, with value $A^{-2}$ and gradient $4aA^{-3}$ at $0$. Hence
$\Delta_x[w\mathcal P](0)=A^{-2}(-8+\tfrac{22}3A)+8A^{-2}(1-\tfrac{11}{12}A)=0$ for every $a\ne0$.
(Script \texttt{code/proofs/verify\_counterexample\_external.py}; a dense solve with $924$ nodes confirms it numerically.)
The residual metric of this tuple couples the degrees, and the cancellation uses $\alpha=d-2$.
\end{example}

\section{Derivative data without function values}\label{sec:birkhoff}

\subsection{Counterexamples}
Komargodski and Levin~\cite[\S3]{KomargodskiLevin2006} extend their Hermite MLS, with weights
$|x-z|^{-\alpha}$, $\alpha\in2\N$, and local spaces containing the constants and the linear
functions, to directional derivatives prescribed at points that need not carry function values,
and state that the derivative data are interpolated, the proof being ``straightforward \dots\ by
slight modifications'' of the co-located case. Condition~\ref{c1} fails for such data: the
symbol of a first derivative differentiates to the constant $1$, which is not in $Q_i$ when no
value is prescribed at the node. By Theorem~\ref{thm:frozen} this does not always cause an
error, but it can, and does in the following examples, computed in exact rational arithmetic
(scripts in \texttt{code/proofs}). In the second example the gradient is given as two
directional derivatives at the same point, as~\cite[\S3]{KomargodskiLevin2006} allow for
gradient data.

\begin{proposition}\label{prop:kl}
Let $d=1$, $m=1$ (local polynomials $a+by$), $\alpha=2$, $\rho_i\equiv1$, and prescribe
$f(0)=f(2)=0$ and $f'(1)=f'(3)=1$. Then
\[
  u(x)=\frac{x\,(x-1)(x-2)\,(x^2-4x+5)}{2x^4-14x^3+37x^2-42x+19},
\]
which satisfies $u(0)=u(2)=0$ but $u'(1)=-1$ and $u'(3)=31/25$.
\end{proposition}

\begin{proof}
With $w_z(x)=(x-z)^{-2}$ the normal equations of~\eqref{eq:functional} for $(a,b)$ are
\[
  \begin{pmatrix} w_0+w_2 & 2w_2\\ 2w_2 & 4w_2+w_1+w_3\end{pmatrix}
  \begin{pmatrix} a\\ b\end{pmatrix}=\begin{pmatrix} 0\\ w_1+w_3\end{pmatrix},
\]
whose solution gives $u=a+bx$ as stated; the denominator has no real zeros. The remaining
values follow by direct computation.
\end{proof}

\begin{proposition}\label{prop:kl2}
Let $d=2$, $m=1$, $\alpha=2$, $\rho_i\equiv1$, and prescribe $f=0$ at $(0,0)$, $(2,0)$, $(0,2)$
and $\nabla f(1,1)=(1,1)$. In coordinates $z=(z_1,z_2)$, with $a=z_1+z_2$, $b=z_1^2+z_2^2$ and
$c=z_1z_2$,
\[
  u(z)=\frac{15ab^2-68b^2-64bc+128ab+16ac-128b-96c+48a}{35b^2-120ab+240b+208c-240a+144},
\]
which vanishes at the three value points, while $\nabla u(1,1)=(5/9,5/9)$.
\end{proposition}

\begin{proof}
The closed form is an exact computation as in Proposition~\ref{prop:kl}, with three unknowns
(script in \texttt{code/proofs}). The gradient at $(1,1)$ also follows without it, from
Proposition~\ref{prop:firstorder}. At $x_i=(1,1)$ we have $Q_i=\operatorname{span}\{\xi_1,\xi_2\}$
and $N_i=\Pi_0$, and $q=\xi_j$ satisfies the hypotheses of that proposition ($\Delta q=0$, and the
derivatives of order at least $2$ vanish). Take $p_i^*(y)=(y_1-1)+(y_2-1)$; on $p_i^*+c$ the
residuals of the three value data are $c-2$ at $(0,0)$ and $c$ at $(2,0)$ and $(0,2)$, so the
frozen minimizer is the constant
\[
  Z(x)=\frac{2w_{(0,0)}(x)}{w_{(0,0)}(x)+w_{(2,0)}(x)+w_{(0,2)}(x)},\qquad
  w_{v}(x)=|x-v|^{-2}.
\]
At $(1,1)$ the three weights equal $1/2$ and their gradients are $(-\frac12,-\frac12)$,
$(\frac12,-\frac12)$ and $(-\frac12,\frac12)$, so $\nabla Z(1,1)=(-\frac49,-\frac49)$,
and~\eqref{eq:firstorder} gives $\partial_ju(1,1)=1+\partial_jZ(1,1)=\frac59$. Finally, $u$ is
$C^\infty$ on $\R^2$ by Theorem~\ref{thm:structure}. (The closed form is obtained off the nodes;
its denominator is positive on $\R^2$, with minimum $11.21\ldots$ near $(0.898,0.898)$ and value $12$
at $(1,1)$; its nodal limits follow from Theorem~\ref{thm:structure}.)
\end{proof}

The variants with $\alpha=4$ or $m=2$ in Section~\ref{sec:kl-num} are numerical tests.

\paragraph{Boundary observations.} At a boundary node with unit normal $n$, a Neumann datum or a
Robin datum $au+b\,\partial_nu$ has the symbol $q(\xi)=a+b\,n\cdot\xi$. Assume that the fit has the
smooth nodal extension of Theorem~\ref{thm:structure} in an ambient neighbourhood of the node, and
that the node carries only this datum. For $b\ne0$ and each $j$ with $n_j\ne0$ the constant symbol $\partial_jq=b\,n_j$ is not
in $Q_i$, and Proposition~\ref{prop:firstorder} gives
\[
  (au+b\,\partial_nu)(x_i)-y_q=b\,n\cdot\nabla_x\bigl[Z(x)(x_i)\bigr]\big|_{x=x_i},
\]
where the polynomial is evaluated at the fixed point $x_i$. The datum is reproduced, for example,
when the frozen minimizer is stationary in the normal direction, or after completion
(Proposition~\ref{prop:completion}). Pointwise reproduction at boundary nodes is distinct from
enforcement along the whole boundary, and the stability of an assembled discretization of a
boundary value problem requires its own analysis.

\subsection{Completion}
Given data at $x_i$ with symbol space $Q_i$, let $\overline{Q}_i$ be the smallest D-invariant
space containing $Q_i$; it has the same maximal degree as $Q_i$, since differentiation lowers
degrees. Choose a basis $\tilde q_{i,1},\dots,\tilde q_{i,r}$ of a complement of $Q_i$ in
$\overline{Q}_i$.

\begin{proposition}[Completion]\label{prop:completion}
Augment the data at $x_i$ by the functionals $\tilde q_{i,l}(D)f(x_i)$ with arbitrary values
$\tilde y_{i,l}$. If Assumption~\ref{ass:main} holds for the original data, it holds for the
augmented data, and every original datum $q\in Q_i$ with $\Delta^{\alpha/2}q=0$ (in particular
every datum of order less than $\alpha$) is reproduced by the augmented interpolant, whatever
the values $\tilde y_{i,l}$.
\end{proposition}

\begin{proof}
The augmented symbols at $x_i$ form a basis of $\overline{Q}_i$, so~\ref{A2} holds;
\ref{A3} is preserved by adding data. The prescribed value $y_q$ of an original datum is
unchanged, because its representation in the augmented basis is unique. Every
$q\in Q_i\subset\overline{Q}_i$ satisfies~\ref{c1} with respect to the D-invariant space
$\overline{Q}_i$, and Corollary~\ref{cor:exact} applies.
\end{proof}

A related defect, a reduced degree of polynomial exactness when lower-order data are missing at
a node, occurs for Shepard-type Hermite--Birkhoff operators~\cite{AllasiaBracco2012,DellAccioDiTommasoSurvey},
where it is avoided by a completeness condition with unisolvent local
problems~\cite{DellAccioDiTommaso2016},~\cite[\S3.4.3]{DellAccioDiTommasoSurvey}. Condition~\ref{c1}
and the completion $\overline Q_i$ are the corresponding notions for SWIMLS: D-invariance asks for
all derivatives of the given symbols, not only for all derivatives of a given order.

The values $\tilde y_{i,l}$ influence the accuracy, not the exactness. Completing lacunary data at a node is also the approach of Dell'Accio, Di Tommaso and
Hormann~\cite[(19)--(21)]{DellAccioDiTommasoHormann2018}, who average the derivatives of local
polynomial interpolants; here the added values may be arbitrary, since exactness does not depend
on them (Proposition~\ref{prop:completion}). In the experiments they are estimated by a non-singular moving least-squares fit of the given
data, with the compactly supported factor $\psi$ of~\eqref{eq:bump} as weight.

\section{Convergence}\label{sec:convergence-theory}

Sections~\ref{sec:main} and~\ref{sec:birkhoff} concern exactness at the nodes. We now bound the
error $u-f$ everywhere, for data sampled from a smooth function $f$. The natural setting is
that of compactly supported weights: they make the problem local, and then a scaling and
compactness argument gives the same order of approximation as for classical moving least
squares.

\subsection{Compactly supported singular weights}
Let $\psi\in C^\infty([0,\infty))$ satisfy $\psi>0$ on $[0,1)$ and $\psi=0$ on $[1,\infty)$, for
instance $\psi(s)=\exp\bigl(1-1/(1-s)\bigr)$ for $s<1$. For a support radius $\delta>0$ we use
the weights
\begin{equation}\label{eq:bump}
  w_j(x)=|x-x_j|^{-\alpha}\,\psi\bigl(|x-x_j|^2/\delta^2\bigr),\qquad \alpha\in2\N .
\end{equation}
Here $\rho_j(x)=\psi(|x-x_j|^2/\delta^2)$ is $C^\infty$ but vanishes outside the ball
$B(x_j,\delta)$, so we replace \ref{A1} and \ref{A3} by
\begin{enumerate}[label=(A\arabic*$'$)]
  \item[(A1$'$)] $\alpha\in2\N$, $w_j(x)=\rho_j(x)|x-x_j|^{-\alpha}$ with $\rho_j\in C^\infty(\Omega)$,
        $\rho_j\ge0$ and $\rho_j(x_j)>0$;
  \item[(A3$'$)] for every $x\in\Omega$, the data at the nodes $x_j$ with $\rho_j(x)>0$ are
        unisolvent on $\Pm$.
\end{enumerate}
Under these assumptions $J_x$ is still strictly convex for every $x\notin X$, and the proofs of
Section~\ref{sec:main} apply verbatim once $U$ is chosen so small that $\rho_i>0$ on $U$ and
every $\rho_j$ that is positive at $x_i$ is positive on $U$: the only place where positivity
of the other weights is used, the strict convexity of the frozen problem, then follows
from~(A3$'$) at $x=x_i$. In Proposition~\ref{prop:necessity}, ``the other nodes'' are those
with $\rho_j(x_i)>0$, and in Corollary~\ref{cor:frozen-cases}(a) the condition is required only
for the $j$ with $w_j\not\equiv0$ near $x_i$. With these readings, the general results of
Sections~\ref{sec:main} and~\ref{sec:birkhoff} (Theorems~\ref{thm:structure}, \ref{thm:error}, \ref{thm:expansion},
\ref{thm:error-frozen} and~\ref{thm:frozen}, their corollaries, and Propositions~\ref{prop:necessity},
\ref{prop:firstorder} and~\ref{prop:completion}) hold for the weights~\eqref{eq:bump};
Propositions~\ref{prop:kl} and~\ref{prop:kl2} and the statements that use analyticity concern
pure power weights.

The data are weighted according to their order. If $q_{j,s}$ is homogeneous of degree
$r_{j,s}$, we minimize
\begin{equation}\label{eq:Jdelta}
  J_x(p)=\sum_{j}w_j(x)\sum_{s=1}^{n_j}\delta^{2r_{j,s}}\bigl(\lambda_{j,s}(p)-y_{j,s}\bigr)^2 .
\end{equation}
The constant factors $\delta^{2r_{j,s}}$ rescale the symbols and the data, and the results of
Sections~\ref{sec:main} and~\ref{sec:birkhoff} apply to the rescaled tuples (see the remark
after Definition~\ref{def:swimls}); they make every term of~\eqref{eq:Jdelta} scale in the same way,
which is what the following proof needs.

\subsection{An error bound}
For a ball $B$ and $f\in C^{m+1}(B)$ let
\[
  |f|_{m+1,B}:=\max_{|\gamma|=m+1}\ \sup_B|D^\gamma f| .
\]
We assume:
\begin{enumerate}[label=(H\arabic*)]
  \item\label{H1} \emph{separation:} $|x_i-x_j|\ge\vartheta\delta$ for $i\ne j$;
  \item\label{H2} \emph{data:} the symbols are homogeneous of degree at most $m$ with coefficient
        vectors of Euclidean norm one, and the tuple $(q_{j,1},\dots,q_{j,n_j})$ at each node
        belongs to a fixed compact set $\mathcal Q$ of linearly independent tuples (for
        example, a finite list of data patterns such as Hermite data of order $k\le m$);
  \item\label{H3} \emph{local norming:} there are $c_0\in(0,1)$ and $C_N$ such that for every
        $x\in\Omega$ and every $p\in\Pm$
        \[
          \max_{|z|\le1}|p(x+\delta z)|\le C_N\max\bigl\{\delta^{r_{j,s}}|\lambda_{j,s}(p)|:\
          |x_j-x|\le c_0\delta\bigr\}.
        \]
\end{enumerate}
Condition~\ref{H3} is a quantitative form of~(A3$'$): the data near $x$ determine a polynomial,
with a constant that does not depend on $x$ or $\delta$.

\begin{theorem}[Convergence]\label{thm:convergence}
Let $u$ be the SWIMLS interpolant with the weights~\eqref{eq:bump} and the
functional~\eqref{eq:Jdelta}, for data $y_{j,s}=\lambda_{j,s}(f)$ of a function $f$, and assume
\ref{H1}--\ref{H3} (which imply (A1$'$), \ref{A2} and (A3$'$)). There is a constant $C$, depending only on $d$, $m$, $\alpha$, $\psi$,
$\vartheta$, $c_0$, $C_N$ and $\mathcal Q$, such that
\begin{equation}\label{eq:convergence}
  |D^\beta(u-f)(x)|\le C\,\delta^{m+1-|\beta|}\,|f|_{m+1,B(x,\delta)}
\end{equation}
for every $x\in\Omega$, the nodes included, every $|\beta|\le m$ and every $f$ whose
restriction to $B(x,\delta)$ is in $C^{m+1}$. In particular, if a family of quasi-uniform node
sets is used with $\delta=ch$, $h$ the fill distance, and~\ref{H3} holds with $c_0$ and $C_N$
independent of $h$, then
$\|D^\beta(u-f)\|_{L^\infty(\Omega)}\le C\,h^{m+1-|\beta|}|f|_{m+1,\Omega_\delta}$ with
$\Omega_\delta=\Omega+B(0,\delta)$, where $C$ now also depends on $c$.
\end{theorem}

The constant comes from a compactness argument and is not explicit. Hypotheses~\ref{H1}--\ref{H3} are what make $C$ independent of
$x$, including at the nodes, where the weights are singular. For function values,
local polynomials and interpolating weights that behave like $|x-x_j|^{-2}$ near the nodes, the
estimate with $\beta=0$ is Levin's approximation-order theorem~\cite[Theorem~5]{Levin1998}, and
our proof follows his: polynomial reproduction, continuity of the coefficients as functions of
the local configuration, and invariance under scaling, for compactly supported $C^\infty$
weights and separated nodes. Theorem~\ref{thm:convergence} extends it to every even $\alpha$,
to Hermite--Birkhoff data (where the scaling of the derivative data in~\eqref{eq:Jdelta} is
essential), and to the derivatives of the interpolant up to order $m$; for non-interpolating
moving least squares with values, error bounds are in~\cite{Wendland2001,Wendland2005} for the
function, in~\cite{Armentano2001} for the function and its first derivatives,
in~\cite{Zuppa2003} for first and second derivatives (local polynomials of degree at most
two), and in~\cite{Mirzaei2015} for derivatives of higher order, in Sobolev norms; for interpolating moving least squares with values, error bounds for the function and its first and
second derivatives are stated in~\cite{SunWangChengHuang2015}.

\begin{proof}
\emph{Step 1: shape functions and reproduction.} The minimizer of~\eqref{eq:Jdelta} is linear in
the data, so $u(x)=\sum_{j,s}a_{j,s}(x)\,y_{j,s}$ with shape functions $a_{j,s}$, which are
$C^\infty$ on $\Omega$ by Theorem~\ref{thm:structure}. Each $a_{j,s}$ vanishes, with all its
derivatives, where $|x_j-x|\ge\delta$: there $w_j$ vanishes identically in a neighborhood or,
on the sphere $|x_j-x|=\delta$, to infinite order, since $\psi$ is flat at $1$. If the
data come from a polynomial $p\in\Pm$, then $J_x(p)=0$, so $p_x=p$ and $u=p$. Hence
$\sum_{j,s}a_{j,s}(x)\lambda_{j,s}(p)=p(x)$ for all $x$, and differentiating in $x$,
\begin{equation}\label{eq:repro}
  \sum_{j,s}D^\beta a_{j,s}(x)\,\lambda_{j,s}(p)=D^\beta p(x),\qquad p\in\Pm .
\end{equation}

\emph{Step 2: error identity.} Fix $x\in\Omega$ and let $T$ be the Taylor polynomial of $f$ of
degree $m$ at $x$. By~\eqref{eq:repro} with $p=T$ and since $D^\beta T(x)=D^\beta f(x)$ for
$|\beta|\le m$,
\[
  D^\beta(u-f)(x)=\sum_{j,s}D^\beta a_{j,s}(x)\,\lambda_{j,s}(f-T).
\]
If $|x_j-x|<\delta$ and $q_{j,s}=\sum_{|\gamma|=r}c_\gamma\xi^\gamma$ with $r=r_{j,s}$, then
$D^\gamma T$ is the Taylor polynomial of degree $m-r$ of $D^\gamma f$ at $x$, and Taylor's
theorem gives $|D^\gamma(f-T)(x_j)|\le C_1\delta^{m+1-r}|f|_{m+1,B(x,\delta)}$ with $C_1$
depending only on $d$ and $m$. Since $|c_\gamma|\le1$ and the number of multi-indices of order
$r\le m$ depends only on $d$ and $m$,
\begin{equation}\label{eq:lebesgue}
  |D^\beta(u-f)(x)|\le C_2\,\delta^{m+1-|\beta|}\,|f|_{m+1,B(x,\delta)}\,\Lambda_\beta(x),
  \qquad
  \Lambda_\beta(x):=\sum_{j,s}\delta^{|\beta|-r_{j,s}}\,|D^\beta a_{j,s}(x)| .
\end{equation}
It remains to bound $\Lambda_\beta$ independently of $x$, $\delta$ and the nodes.

\emph{Step 3: scaling.} Let $z_j=(x_j-x)/\delta$ for the nodes with $|z_j|\le1$, and for
$p\in\Pm$ let $\tilde p(z)=p(x+\delta z)$, a bijection of $\Pm$. Because $q_{j,s}$ is
homogeneous, $\lambda_{j,s}(p)=\delta^{-r_{j,s}}\tilde\lambda_{j,s}(\tilde p)$ with
$\tilde\lambda_{j,s}(\tilde p)=(q_{j,s}(D)\tilde p)(z_j)$, and $w_j(x)=\delta^{-\alpha}\tilde w(z_j)$
with $\tilde w(z)=|z|^{-\alpha}\psi(|z|^2)$. Hence
\[
  J_x(p)=\delta^{-\alpha}\sum_j\tilde w(z_j)\sum_s\bigl(\tilde\lambda_{j,s}(\tilde p)
  -\delta^{r_{j,s}}y_{j,s}\bigr)^2 .
\]
So $\tilde p_x$ is the SWIMLS fit, evaluated at the origin, of the \emph{configuration}
$\mathcal C=(z_j,Q_j)_j$ with data $\delta^{r_{j,s}}y_{j,s}$, where $Q_j$ is the tuple of symbols at
$x_j$, and $u(x)=\tilde p_x(0)$. Denote by $\tilde a_{j,s}(\mathcal C)$ the shape functions of this scaled
problem at the origin; for configurations with a point at the origin ($x\in X$) they are
defined by continuous extension, which exists by Step~5(b). Then $a_{j,s}(x)=\delta^{r_{j,s}}\tilde a_{j,s}(\mathcal C(x))$, and since moving
$x$ translates all $z_j$ at once (near a given $x$ we keep the points of $\mathcal C(x)$:
points outside the closed unit ball stay outside, and points leaving it have zero weight),
\[
  \delta^{|\beta|-r_{j,s}}|D^\beta a_{j,s}(x)|=\bigl|(E^\beta\tilde a_{j,s})(\mathcal C(x))\bigr|,\qquad
  E:=\sum_l\nabla_{z_l}.
\]
Thus $\Lambda_\beta(x)=\tilde\Lambda_\beta(\mathcal C(x))$ with
$\tilde\Lambda_\beta(\mathcal C):=\sum_{j,s}|E^\beta\tilde a_{j,s}(\mathcal C)|$, a function of the configuration
alone, in which $\delta$ no longer appears.

\emph{Step 4: the admissible configurations form a compact set.} By~\ref{H1}, a configuration has
$n\le M(d,\vartheta)$ points in the closed unit ball, at mutual distances at least $\vartheta$. By~\ref{H2}
its symbol tuples lie in $\mathcal Q$. By~\ref{H3}, with $\tilde p$ in place of $p$,
\begin{equation}\label{eq:scaled-norming}
  \max_{|z|\le1}|\tilde p(z)|\le C_N\max\{|\tilde\lambda_{j,s}(\tilde p)|:\ |z_j|\le c_0\}
  \qquad(\tilde p\in\Pm).
\end{equation}
Let $\mathcal K$ be the set of all configurations with these three properties. Each property is
preserved under limits. For~\eqref{eq:scaled-norming}, pass to a subsequence with a fixed number
of points, a fixed labeling and a fixed index set $S=\{j:|z_j|\le c_0\}$; the limit points
with $j\in S$ again satisfy $|z_j|\le c_0$, and $\tilde\lambda_{j,s}(\tilde p)$ depends
continuously on $z_j$ and $Q_j$, so the inequality passes to the limit. Hence $\mathcal K$ is compact, as a finite union, over $n\le M$, of closed and
bounded sets.

\emph{Step 5: continuity.} We show that every $\mathcal C_0\in\mathcal K$ has a neighborhood, in the
space of all $(z_j,Q_j)$ with independent tuples $Q_j$, on which all $\tilde a_{j,s}$ are
$C^\infty$ functions of $(z_j,Q_j)_j$. Then $\tilde\Lambda_\beta$ is continuous on
$\mathcal K$, hence bounded by a constant $C_\beta$, and~\eqref{eq:convergence} follows
from~\eqref{eq:lebesgue} with $C=C_2\max_{|\beta|\le m}C_\beta$. Note that $\tilde w$ is
$C^\infty$ on $\R^d\setminus\{0\}$, including the sphere $|z|=1$, because $\psi$ is flat at $1$;
points with $|z_j|\ge1$ have zero weight and can be added or removed freely.

\emph{(a) No point at the origin.} This is the non-singular case of classical moving least
squares~\cite{Wendland2005,Mirzaei2015}. Let $\ell_{j,s}(\mathcal C)\in\R^{\dim\Pm}$ represent
$\tilde\lambda_{j,s}$ in a fixed basis of $\Pm$; it is polynomial in $z_j$ and linear in $Q_j$. The
Gram matrix $G(\mathcal C)=\sum_j\tilde w(z_j)\sum_s\ell_{j,s}\ell_{j,s}^{\mathsf T}$ is $C^\infty$ near
$\mathcal C_0$, and it is positive definite at $\mathcal C_0$: a polynomial annihilated by all data with
$\tilde w(z_j)>0$ is annihilated by those with $|z_j|\le c_0$, hence vanishes
by~\eqref{eq:scaled-norming}. So $G^{-1}$, and with it the shape functions
$\tilde a_{j,s}=e^{\mathsf T}G^{-1}\tilde w(z_j)\ell_{j,s}$ (with $e$ the evaluation at $0$),
are $C^\infty$ near $\mathcal C_0$.

\emph{(b) A point at the origin.} By~\ref{H1}, at most one point, say $z_i$, is near the origin.
We repeat the proof of Theorem~\ref{thm:structure} with the configuration as the parameter in
place of $x$. Write $\tilde p(z)=P(z-z_i)$, so that the data at $z_i$ become $q_{i,s}(D)P(0)$
and do not depend on $z_i$, while all other data and the evaluation $\tilde p(0)=P(-z_i)$ depend
polynomially on the configuration. Dividing the scaled functional by $\tilde w(z_i)$ gives
$|\Lambda_iP-\tilde y_i|^2+t\,B_{\mathcal C}(P)$ with $t=|z_i|^\alpha$, a polynomial in $z_i$, and $B_{\mathcal C}$
smooth in $\mathcal C$ near $\mathcal C_0$. The kernel $N_i$ of $\Lambda_i$ depends on $Q_i$, but since $\Lambda_i$
has full rank it can be written, near $Q_{i}^0$, as the graph of a linear map from a fixed
space that depends rationally on $Q_i$. The implicit function theorem then applies as in the
proof of Theorem~\ref{thm:structure}: the first diagonal block of the Jacobian is invertible
because $Q_i$ is independent, and the second, the Hessian of the frozen problem on $N_i$, is
positive definite by~\eqref{eq:scaled-norming}, which involves the point $z_i=0$. It yields a
$C^\infty$ function of $(\mathcal C,t)$. This function is the minimizer whenever $t>0$: the
map $F$ is affine in the unknowns, its linear part is invertible near $(\mathcal C_0,0)$, and
for $t>0$ the substitution $r=ts$ maps its zeros bijectively onto the critical points of the
scaled functional; a positive semidefinite quadratic with exactly one critical point has a
nonsingular, hence positive definite, Hessian, and that point is its unique minimizer; composed with
$t=|z_i|^\alpha$ it gives the shape functions near $\mathcal C_0$, as $C^\infty$ functions of $\mathcal C$.
\end{proof}

\begin{remark}\label{rem:convergence}
\begin{enumerate}[label=(\alph*)]
  \item \emph{Compact support.} The proof uses that only the finitely many nodes in
        $B(x,\delta)$ influence $u(x)$, so that the scaled configurations form a compact set.
        For weights with a Gaussian factor every node contributes, and an extension would need
        estimates of the tails; Levin already expected such an extension for
        values~\cite[p.~1524]{Levin1998}, and the experiments of Section~\ref{sec:numerics}
        show the same root-mean-square rates for such weights.
  \item \emph{Scaling of derivative data.} The factors $\delta^{2r_{j,s}}$ in~\eqref{eq:Jdelta}
        make the scaled problem independent of $\delta$. Without them the relative weight of
        derivative data grows like $\delta^{-2r}$ as $\delta\to0$, and the argument does not
        apply.
  \item \emph{The norming condition.} If the data contain the function values, \ref{H3} holds
        as soon as the value data alone satisfy it, since adding data can only increase the
        right-hand side. For values, local norming conditions of this type are the basis of the
        approximation theory of moving least squares on quasi-uniform nodes with $\delta$ a
        sufficiently large multiple of the fill distance~\cite[Chapters~3 and~4]{Wendland2005}.
  \item \emph{Gaps and completion.} The theorem applies to any data satisfying
        \ref{H1}--\ref{H3}, with or without gaps, and so to completed data
        (Proposition~\ref{prop:completion}) as well; the added symbols can be taken homogeneous,
        since derivatives of homogeneous symbols are homogeneous. If the added values are only estimates,
        with errors $\eta$, then $u$ changes by $\sum a_{j,s}\eta_{j,s}$, which by Step~3 is at
        most $\tilde\Lambda_0\max_{j,s}\delta^{r_{j,s}}|\eta_{j,s}|$ in absolute value, where
        $\tilde\Lambda_0\le C_\beta$ with $\beta=0$ is the bound of Step~5.
  \item \emph{Smoothness is not enough for the rate.} The interpolant is $C^\infty$ under
        Assumption~\ref{ass:main} alone (Theorem~\ref{thm:structure}), for any data and node
        configuration. The rate~\eqref{eq:convergence} needs more: a local norming constant
        \ref{H3} that is uniform in $x$ and $\delta$, and the scaling of the derivative data
        in~\eqref{eq:Jdelta}. Without them the interpolant is still smooth, but the constants in
        the error bound need not be uniform as $\delta\to0$; Section~\ref{sec:convergence} shows a case
        where~\ref{H3} fails and the rate is lost.
\end{enumerate}
\end{remark}

\medskip\noindent\textbf{Compact support in practice.}
The exactness results of Sections~\ref{sec:main} and~\ref{sec:birkhoff} hold for any smooth
positive factors $\rho_j$, and pure powers keep the formulas simplest. For computation, however,
we recommend the compactly supported weights~\eqref{eq:bump}, which are used in all our
experiments except where a result assumes pure powers and in one comparison with Gaussian factors. With them, (i)~$u(x)$ depends only on the
nodes in $B(x,\delta)$, so that, once the active nodes are located, separation bounds the number of
rows of the local problem at fixed dimension and degree, and methods built on SWIMLS have sparse
matrices; (ii)~since $\psi$ is flat at $1$, a node enters
or leaves the support with its weight and all derivatives of the weight equal to zero, so $u$
stays $C^\infty$, whereas truncating a weight with unbounded support, as any implementation with a
cutoff does, can introduce small jumps; (iii)~the exact definition keeps all rows with positive
weight, and any numerical truncation of small rows must preserve the rank and the accuracy; (iv)~changing or adding a datum changes $u$
only within distance $\delta$ of its node; and (v)~Theorem~\ref{thm:convergence} applies. The price
is the norming condition~\ref{H3}: the support must contain enough data, and
Section~\ref{sec:convergence} shows that the rate is lost when it does not. On non-uniform node
sets the radius can follow the local density of the nodes, as in Renka's modified Shepard
method~\cite{Renka1988} and in data-dependent choices of the MLS
neighborhood~\cite{LipmanCohenOrLevin2006}; Theorem~\ref{thm:convergence} is stated for a constant
radius.

\section{Numerical experiments}\label{sec:numerics}
The experiments test the theory of Sections~\ref{sec:main} and~\ref{sec:birkhoff} datum by
datum, and the convergence theorem of Section~\ref{sec:convergence-theory}. They use a numerically stable evaluator of SWIMLS, described in
Appendix~\ref{sec:evaluation}, which stays accurate to rounding level as close to the nodes as we
tested ($10^{-14}$). Whether a datum is reproduced is decided in high-precision arithmetic
(Appendix~\ref{sec:verification}); the outcome is never borderline: reproduced data have errors
below $10^{-18}$, the others above $10^{-2}$. Unless stated otherwise, nodes are random, the weights are the compactly supported
weights~\eqref{eq:bump} (in Sections~\ref{sec:hermite-num} and~\ref{sec:kl-num} with $\delta=3$ in one
dimension and $\delta=1.5$ in the unit square or cube), the data values are random numbers (exactness does not depend on them being samples of a function),
and every node other than the one under study carries Hermite data. Scripts, logs and data are
in the accompanying repository, \url{https://github.com/davidfgarcia/public-hermite-birkhoff}
(release v0.2.3).

\subsection{Hermite and Hermite--Birkhoff data}\label{sec:hermite-num}
We first checked every datum at a node with classical Hermite data, of orders $k\in\{2,3,4,5,7\}$ in
one, two and three dimensions and with $\alpha$ from $2$ to $6$, and at a node carrying the
harmonic symbols of degree at most $3$: $92$ data in all. A datum is reproduced exactly when
$\Delta^{\alpha/2}q=0$ and not otherwise. Corollary~\ref{cor:hermite} predicts the reproduced
data, and Proposition~\ref{prop:necessity}, which allows any factors $\rho_j$, predicts the
failures with $\Delta^{\alpha/2}q$ constant. The other failures agree with
Conjecture~\ref{conj:char}, but because of the factors $\rho_j\not\equiv1$ they lie outside its pure-power
setting and do not test it (Remark~\ref{rem:conj}). For instance,
at $\alpha=2$ in three dimensions, $\partial_x\partial_y\partial_z f$ is reproduced while
$\partial_x^2 f$ has an error of $33$. The error identities of Example~\ref{ex:hermite2d} hold to
all twelve digits computed: at a node with Hermite data of order $3$ in two dimensions,
$\alpha=2$ and pure power weights, $e(\partial_x^2)=e(\partial_y^2)=-45.904682196$ and
$e(\partial_x^3)=3e(\partial_x\partial_y^2)=599.09999304$.

Next, one node carries a pattern with gaps, such as $\{f,\partial_{xx}f\}$,
$\{f,\partial_xf,\partial_{xy}f\}$, $\{f,\Delta f\}$ or $\{\partial_xf\}$ alone: $23$ patterns in
one and two dimensions, most of them with gaps, plus the two settings of Section~\ref{sec:kl-num}, $83$ data in all.
Again conditions~\ref{c1} and~\ref{c2} predict every outcome. For example, $\partial_{xy}f$ is
not reproduced in the pattern $\{f,\partial_xf,\partial_{xy}f\}$, because its derivative
$\xi_2$ is missing from the node, and $\Delta f$ is not reproduced in $\{f,\Delta f\}$.

\subsection{When condition (i) is not needed}\label{sec:frozen-num}
The configurations above are generic. Theorem~\ref{thm:frozen} predicts that special ones
behave differently, and they do. In each configuration of the following table condition~\ref{c1}
fails and yet the datum is reproduced; a small perturbation that destroys the special structure
makes the error reappear.

\smallskip
\begin{center}\footnotesize
\begin{tabular}{@{}llll@{}}
\toprule
configuration & datum & reason & error\\
\midrule
1D: $f'(0)$, $f(1)$, $f'(5/2)$; $m=1$, $\alpha=2$ & $f'$ at $0$, $5/2$ & Cor.~\ref{cor:frozen-cases}(b) & $<10^{-44}$\\
\quad add $f(4)$ & & & $0.21$--$2.1$\\
2D, $K=2$: $\nabla f(x_1)$; $f,\nabla f,\nabla^2f$ at $x_2$; $m=2$, $\alpha=2$ & $\partial_x,\partial_y$ & Cor.~\ref{cor:frozen-cases}(a) & $<10^{-39}$\\
\quad add a third node & & & $0.03$--$0.46$\\
2D, $K=2$: $f,\partial_{xx}f$ at $x_1$; Hermite $k=2$ at $x_2$; $\alpha=4$ & $\partial_{xx}$ & Cor.~\ref{cor:frozen-cases}(a) & $\le1.1\cdot10^{-28}$\\
\quad add a third node & & & $2.9$--$3.3$\\
2D: $\partial_xf(0)$; others on the $z_2$-axis; $m=1$, $\alpha=2$ & $\partial_x$ & Prop.~\ref{prop:firstorder} & $<10^{-37}$\\
\quad move the others by $0.05$ & & & $0.08$--$0.16$\\
\bottomrule
\end{tabular}
\end{center}
\smallskip

\noindent In the symmetric configuration (last two rows) the weights of the other nodes are even
in the first coordinate, so $\partial_{x_1}Z(x_i)=0$ and the first-order error~\eqref{eq:firstorder} vanishes
for $q=\xi_1$. The configurations of this subsection use pure power weights. Conversely, with
two nodes carrying Hermite data of order $3$ and $\alpha=2$ (pure power weights), where the
frozen minimizer is constant and condition~(i) holds, every datum with $\Delta q\ne0$ fails,
with errors between $4.9$ and $83$, as Theorem~\ref{thm:frozen} allows; since these data have
degree at most $3<2\alpha$, this is a check of Proposition~\ref{prop:twonodes}.

\subsection{Derivatives at points without values}\label{sec:kl-num}
In the setting of~\cite[\S3]{KomargodskiLevin2006}, eight random points carry values, eight
other points carry gradients, the weights are pure powers $|x-x_i|^{-\alpha}$ and the local space is
$\Pi_1$ or $\Pi_2$. For $m\in\{1,2\}$ and $\alpha\in\{2,4\}$, none of the $24$ gradient
components checked is reproduced; the errors lie between $0.06$ and $4.5$. After completion (Proposition~\ref{prop:completion}), the six components checked, for $m=2$
and $\alpha=2$, are reproduced, as the proposition guarantees for all four choices, and completion also repairs all $13$ data of the
patterns of Section~\ref{sec:hermite-num} that fail because of condition~(i); the two that fail
because of condition~(ii) cannot be repaired by completion. Exactness is not free in
accuracy, though: with values at $1024$ Halton points and gradients at $1024$ others for
Franke's function, the maximum error is $5.2\cdot10^{-4}$ without and $9.8\cdot10^{-4}$ with
completion, because the added values are only estimates (here from a non-singular
least-squares fit of the given data with the factor $\psi$ of~\eqref{eq:bump} as weight).

\subsection{Accuracy}\label{sec:convergence}
\begin{figure}[t]
  \centering
  \includegraphics[width=\textwidth]{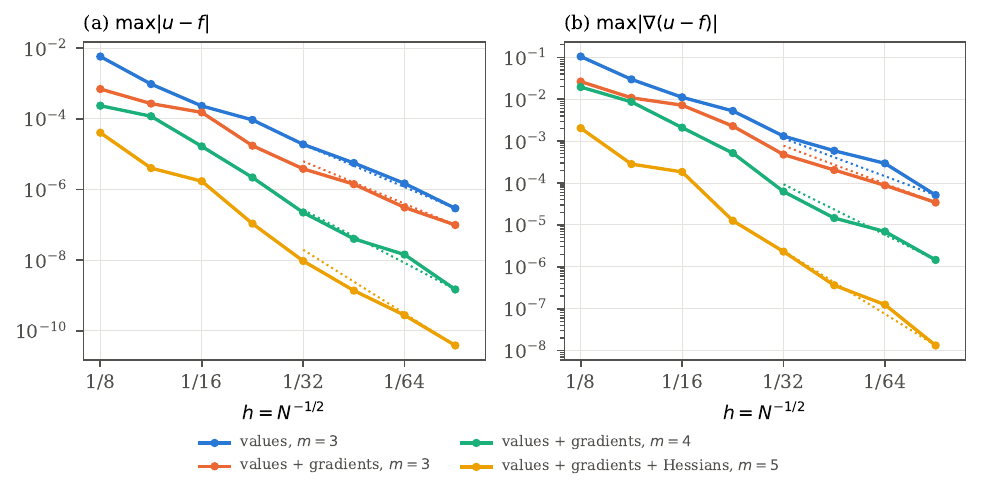}
  \caption{Maximum errors for Halton nodes with compactly supported weights,
  $\delta=2h$ ($3h$ for values); $\alpha=2$, and $\alpha=4$ with Hessian data. Dotted lines
  have the slopes $m+1$ in (a) and $m$ in (b) predicted by Theorem~\ref{thm:convergence}.}
  \label{fig:convergence}
\end{figure}

Theorem~\ref{thm:convergence} predicts errors of order $h^{m+1}$ for $u$ and $h^m$ for its
gradient. We tested this on $N=64,\dots,8192$ Halton points in the unit square, with the
compactly supported weights~\eqref{eq:bump}, $\delta=ch$ for $c\in\{2,3,4\}$, $h=N^{-1/2}$,
the scaled functional~\eqref{eq:Jdelta}, and data of order $k\le2$ from a smooth test
function; errors are measured on a $33\times33$ grid in $[0.1,0.9]^2$, and gradients by
fourth-order finite differences with step $h/100$. In all cases where the support contains
enough nodes, least-squares fits of the maximum error over all resolutions give rates
$2.8$--$3.2$ for $m=2$, $3.6$--$3.9$ for $m=3$, $5.0$--$5.1$ for $m=4$ and $5.7$--$5.9$ for
$m=5$ with Hessian data, and gradient rates $1.9$--$2.1$, $2.5$--$3.0$, $3.9$--$4.1$ and
$4.7$--$4.9$ (Figure~\ref{fig:convergence}). For values with $m=5$, some local fits at $c=3$ ($N\le256$) and
$c=4$ ($N=64$) have fewer nodes than $\dim\Pi_5=21$; over the resolutions where every fit has
enough nodes ($N\ge512$ for $c=3$, $N\ge128$ for $c=4$) the rates are $6.4$ and $6.7$ for $u$
and $5.4$ and $5.8$ for the gradient. All other rates quoted here are least-squares slopes over
all eight resolutions; slopes over the three finest resolutions
alone scatter more (for instance $4.35$--$4.44$ instead of $3.63$--$3.82$ for $m=3$ with Hessian data),
and the experiment script prints both. The Halton points are
not uniformly separated (their separation, relative to $h$, falls from $0.56$ to $0.14$ over
this range), so they do not satisfy~\ref{H1} with a fixed constant. The maximum error samples the worst local
configuration and fluctuates from one node set to the next. On periodically jittered grids, which
satisfy~\ref{H1} with a fixed constant and
where the local configurations repeat at every resolution, fits over all resolutions give
root-mean-square rates within $0.07$ of $m+1$ for $u$ and of $m$ for the gradient, for the
five data types and degrees tested. When the support is too small for the local
norming condition~\ref{H3}, as for values with $m=3$ or $5$ and $c=2$, some local fits have fewer
nodes than $\dim\Pi_m$ (for $m=5$, all of them), the solver returns the minimum-norm solution
there, and the error does not converge at the predicted rate (fitted rates $1.2$ and $0.4$), which illustrates that the
condition cannot simply be dropped.

A second study with Gaussian factors instead of compact support gave the same rates for the
root-mean-square error (within $0.53$ of $m+1$, over $44$ parameter combinations). The
experiment above also shows what derivative data buy: on a fixed node set they reduce the error,
e.g.\ for $N=4096$ and $m=5$ the root-mean-square error is $1.9\cdot10^{-10}$ with values
($\alpha=2$) and $2.0\cdot10^{-11}$ with values, gradients and Hessians ($\alpha=4$), each at its
best $c$; but per number of data values alone were more accurate in that test ($1.9\cdot10^{-10}$
with $4096$ values against $1.1\cdot10^{-9}$ with Hessian data at $1024$ nodes, i.e.\ $6144$ values). Derivative
data pay off when nodes are expensive and derivatives are cheap, as with adjoint gradients.

\section{Conclusions}\label{sec:conclusions}
Singular-weight moving least squares extends from function values to arbitrary linear
differential data with no change to its definition: one weighted least-squares problem per
evaluation point, with no mesh, no global system and no poisedness condition beyond
unisolvency of all the data on the local polynomial space. The interpolant is $C^\infty$, and
Theorem~\ref{thm:error} accounts exactly for the error in every datum. Two mechanisms can
spoil a datum: the singularity of the weight, which acts through $\Delta^{\alpha/2}$, and the
motion of the frozen minimizer, which acts only on data whose derivatives are missing at their
node. The first is removed by choosing $\alpha$ larger than the order of the data, the second by
completing the data at the node. For computation, the singular weight should be
multiplied by a smooth factor with compact support, which makes the method local and keeps the
interpolant smooth, and is the setting of the convergence theorem. That theorem is an
approximation guarantee for smooth targets under a uniform local norming condition; it does not
assert a rate for arbitrary node patterns.

Several questions remain open. Conjecture~\ref{conj:char} asks whether $\Delta^{\alpha/2}q\ne0$
always causes an error in generic configurations when the symbols at $x_i$ are homogeneous (without
this restriction it fails, Example~\ref{ex:counterhomog}); we proved it when $\Delta^{\alpha/2}q$ is a
non-zero constant and, with two nodes, when $\Delta^\alpha q=0$ (in particular for data of degree
less than $2\alpha$), and Example~\ref{ex:cancellation} shows that special configurations can
reproduce such a datum exactly. Beyond the
first-order formula~\eqref{eq:firstorder}, we do not know exactly which configurations of the
other nodes make condition~\ref{c1} unnecessary. Theorem~\ref{thm:convergence} assumes compactly supported weights and a local
norming condition; extending it to weights with unbounded support, and verifying the norming
condition for Hermite--Birkhoff data without function values, are natural next steps.
Finally, the values added by completion affect the accuracy, not the exactness, and better
ways of estimating them would reduce the accuracy penalty observed in
Section~\ref{sec:numerics}.

Data given by a differential equation, such as $\Delta u(x_i)$, are Hermite--Birkhoff data like
any other; the application of SWIMLS to boundary value problems will be presented separately.

\section*{Acknowledgments}
The author gratefully acknowledges the AI tools named below: with their help, an idea from 2003 that had waited more than twenty years
became the theory presented here in a few months. The questions, the direction of the work and the final
judgment on every result remained the author's.

\section*{Origin of the work}
The method studied in this article grew out of the author's doctoral work on meshless methods
at Oxford Brookes University: in 2003 the author used compactly supported smooth weights
multiplied by a singular factor to impose essential and, pointwise, natural boundary conditions,
and then studied the resulting interpolation of values and derivatives in its own right,
independently of boundary value problems. This work was not published. The analysis presented here
was carried out in 2026.

\section*{Declaration of generative AI use}
During the preparation of this work the author used generative AI tools: Claude (Anthropic) as an
assistant for derivations, numerical experiments, literature searches and drafting; Codex
(OpenAI) as the main reviewer; and, to a lesser extent, Gemini (Google) as a second reviewer. The
examples and identities were checked by computation, in exact rational arithmetic or numerically,
with the scripts in the public repository. The author takes full responsibility for the content of the article.

\section*{Competing interests}
The author has filed a US provisional patent application (No.~64/187,586, October 29, 2026)
related to the methods studied in this article. The code is available under the PolyForm
Noncommercial License~1.0.0.

\FloatBarrier
\appendix

\section{The evaluator}\label{sec:evaluation}
\begin{figure}[t]
  \centering
  \includegraphics[width=0.9\textwidth]{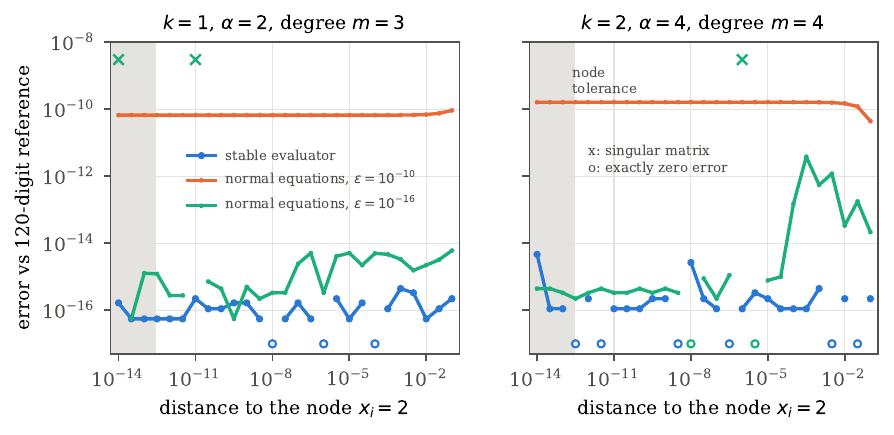}
  \caption{Error of the evaluation near the node $x_i=2$ (nodes $1,2,3,4$ with Hermite data of
  order $k$, random values and pure power weights), against a 120-digit reference. Crosses mark singular normal
  equations, open circles errors that are exactly zero. The shaded band marks the distances within
  the node tolerance, where the evaluator uses the formula at the node.}
  \label{fig:stability}
\end{figure}

The usual implementation of interpolating MLS replaces $|x-x_i|^{-\alpha}$ by
$(|x-x_i|^\alpha+\varepsilon)^{-1}$ and solves the normal equations. This gives up exactness at
the nodes and, near a node, squares the condition number of the weighted system, which grows
like $|x-x_i|^{-\alpha/2}$.
Our evaluator avoids both problems; it is in the accompanying code.

\subsection{Basis and weights}
 At the evaluation point $x$ we use the monomials
$((y-x)/h)^\beta$, $|\beta|\le m$, with a length scale $h$, so that $u(x)$ is the first
coefficient. The weights are the compactly supported weights~\eqref{eq:bump}, pure powers
$|x-x_i|^{-\alpha}$, or, for comparison, $w_i(x)=|x-x_i|^{-\alpha}e^{-|x-x_i|^2/\delta^2}$; they are
computed as logarithms and normalized by their maximum, and nodes whose normalized weight is below
a cutoff are dropped (for weights with unbounded support this truncates them). The cutoff is measured relative to
the strongest node \emph{other than} the nearest one; measured relative to the nearest node,
it would drop all other nodes close to a node and destroy the information that fixes $\nu$.
Rows of derivative data of order $r$ are multiplied by $\ell^{r}$ for a length $\ell$; this
rescales the tuples, to which the results of Section~\ref{sec:main} apply (remark after
Definition~\ref{def:swimls}).

\subsection{Least squares}
 The weighted system $W^{1/2}A\,a\approx W^{1/2}b$ is solved by an
SVD-based least-squares solver rather than through the normal equations. Close to a node $x_i$
the rows of $x_i$ dominate the others by a factor $\theta^{-1}$ with $\theta\sim|x-x_i|^{\alpha/2}$.
The light rows carry the information that fixes $\nu(x)$, and a standard solver resolves them only
to relative accuracy of order $\varepsilon_{\mathrm{mach}}/\theta$ (and not at all through the
normal equations once $\theta^2<\varepsilon_{\mathrm{mach}}$). When $\theta<10^{-3}$ we therefore
solve an exact reformulation. Let $A_{\mathrm h}$ and $A_{\mathrm l}$ be the heavy and light weighted
rows, with right-hand sides $b_{\mathrm h}$ and $b_{\mathrm l}$, let $U_1$ and $U_2$ be orthonormal
bases of the row space and the null space of $A_{\mathrm h}$, and let $\hat c$ be the least-squares
solution of $A_{\mathrm h}U_1c=b_{\mathrm h}$. Writing $a=U_1(\hat c+\theta\,e)+U_2v$ and dividing the
objective by $\theta^2$ gives the problem
\[
  \min_{e,v}\ \|A_{\mathrm h}U_1e\|^2+\bigl\|A_{\mathrm l}U_1e+\theta^{-1}A_{\mathrm l}U_2v
  -\theta^{-1}(b_{\mathrm l}-A_{\mathrm l}U_1\hat c)\bigr\|^2,
\]
whose blocks are well scaled; it has the same minimizer and is the discrete counterpart of the
decomposition~\eqref{eq:structure}; it adapts the null-space approach to heavily weighted least
squares~\cite{Bjorck1996}. The component $v$ in the null space of $A_{\mathrm h}$, the
counterpart of $\nu(x)$, is determined only if $A_{\mathrm l}U_2$ has full column rank. Any
truncation of the light rows, by the weight cutoff or by a rank threshold in the solver, must
therefore keep enough of them for this rank; otherwise the invisible component is no longer
fixed by the other nodes, and the result is not the SWIMLS interpolant.

\subsection{At the nodes}
 At $x=x_i$, and within a tolerance of $10^{-13}$ times the size of the
node set, we use the limit of Theorem~\ref{thm:structure}: the data
at $x_i$ are imposed as equality constraints, and the remaining freedom in $N_i$ is fixed by
minimizing the frozen functional~\eqref{eq:frozen}; then $u(x_i)=(p_i^*+Z(x_i))(x_i)$.

\subsection{Accuracy}
 Figure~\ref{fig:stability} compares the evaluator with a reference
computed with 120 significant digits, as the evaluation point approaches a node. Its error
stays at the level of rounding (below $5\cdot10^{-15}$) down to distance $10^{-14}$; the three smallest distances are within the node
tolerance and use the formula at the node, which there serves as a numerical approximation of the
moving output. With $\varepsilon=10^{-10}$ the
regularized normal equations have errors up to $1.6\cdot10^{-10}$, the size of the
regularization; with $\varepsilon=10^{-16}$ the errors reach $4\cdot10^{-12}$ and the matrix is
numerically singular at some distances.

\section{Numerical checks of the nodal error}\label{sec:verification}
The experiments of Section~\ref{sec:numerics} estimate the error in a datum $q$
by computing $\fpz{q}{u}{x_i}$ in high-precision arithmetic (\texttt{mpmath}). The interpolant
is evaluated from the normal equations at a working precision of
$40+(2\alpha+|\beta|+5)\,|\log_{10}r|$ digits, and $D^\beta u(x_i)$ is taken with a
tensor-product Chebyshev stencil of radius $r$ in the variables with $\beta_j>0$, which is
exact for polynomials of degree up to (at least) $\beta_j+5$ in each of them and never samples the
node itself. In Section~\ref{sec:numerics} a datum is classified as reproduced (numerically
consistent with exactness) if $|\fpz{q}{u}{x_i}-y_q|\le10^{-12}\max(1,|y_q|)$ for both $r=10^{-6}$
and $r=10^{-5}$, and as not reproduced if the inequality fails for both. These classifications
support the proved statements; they do not replace them.
Mixed outcomes never occurred, with a wide margin: over the $221$ data of
Sections~\ref{sec:hermite-num}--\ref{sec:frozen-num}, the reproduced ones have errors between
$6\cdot10^{-55}$ and $9\cdot10^{-25}$ at $r=10^{-6}$ (at most $9\cdot10^{-19}$ at
$r=10^{-5}$), and their errors scale like $r^6$ or $r^8$, as the stencil error does; the
others have errors of at least $0.01$, identical at both radii.


\begin{thebibliography}{99}

\bibitem{AllasiaBracco2012}
G.~Allasia and C.~Bracco, Multivariate {H}ermite--{B}irkhoff interpolation by a class of
cardinal basis functions, Appl. Math. Comput. \textbf{218} (2012), 9248--9260,
doi:10.1016/j.amc.2012.03.002.

\bibitem{Armentano2001}
M.~G. Armentano, Error estimates in {S}obolev spaces for moving least square
approximations, SIAM J. Numer. Anal. \textbf{39} (2001), no.~1, 38--51,
doi:10.1137/S0036142999361608.

\bibitem{AtluriChoKim1999}
S.~N. Atluri, J.~Y. Cho, and H.-G. Kim, Analysis of thin beams, using the meshless local {P}etrov--{G}alerkin method, with generalized moving least squares interpolations, Comput. Mech. \textbf{24} (1999), no.~5, 334--347, doi:10.1007/s004660050456.

\bibitem{BehzadanShodjaKhezri2011}
A.~Behzadan, H.~M. Shodja, and M.~Khezri, A unified approach to the mathematical analysis of generalized {RKPM}, gradient {RKPM}, and {GMLS}, Comput. Methods Appl. Mech. Engrg. \textbf{200} (2011), 540--576, doi:10.1016/j.cma.2010.07.017. 

\bibitem{Bjorck1996}
{\AA}.~Bj{\"o}rck, Numerical Methods for Least Squares Problems, SIAM, Philadelphia, 1996,
doi:10.1137/1.9781611971484.

\bibitem{deBoor2005}
C.~de Boor, Ideal interpolation, \emph{Approximation Theory XI: Gatlinburg 2004} (C.~K. Chui, M.~Neamtu, and L.~L. Schumaker, eds.), Nashboro Press, Brentwood, TN, 2005, pp.~59--91.

\bibitem{deBoorRon1990}
C.~de Boor and A.~Ron, On multivariate polynomial interpolation, Constr. Approx. \textbf{6} (1990), no.~3, 287--302, doi:10.1007/BF01890412.

\bibitem{deBoorRon1992}
C.~de Boor and A.~Ron, The least solution for the polynomial interpolation problem, Math.
Z. \textbf{210} (1992), 347--378, doi:10.1007/BF02571803.

\bibitem{BosSalkauskas1989}
L.~P. Bos and K.~\v{S}alkauskas, Moving least-squares are {B}ackus--{G}ilbert optimal, J. Approx.
Theory \textbf{59} (1989), no.~3, 267--275, doi:10.1016/0021-9045(89)90090-7.

\bibitem{CalderonZygmund1964}
A.~P. Calder\'on and A.~Zygmund, On higher gradients of harmonic functions, Studia Math.
\textbf{24} (1964), no.~2, 211--226, doi:10.4064/sm-24-2-211-226.

\bibitem{ChandrasekaranGormanMhaskar2018}
S.~Chandrasekaran, C.~H. Gorman, and H.~N. Mhaskar, Minimum {S}obolev norm interpolation of
scattered derivative data, J. Comput. Phys. \textbf{365} (2018), 149--172,
doi:10.1016/j.jcp.2018.03.014.

\bibitem{Coman1998}
Gh.~Coman, Shepard operators of {B}irkhoff-type, Calcolo \textbf{35} (1998), no.~4,
197--203, doi:10.1007/s100920050016.

\bibitem{DawesThompsonGuoWagnerMinkoff2007}
R.~Dawes, D.~L. Thompson, Y.~Guo, A.~F. Wagner, and M.~Minkoff, Interpolating moving least-squares
methods for fitting potential energy surfaces: Computing high-density potential energy surface data
from low-density ab initio data points, J. Chem. Phys. \textbf{126} (2007), no.~18, 184108,
doi:10.1063/1.2730798.

\bibitem{DawesThompsonWagnerMinkoff2008}
R.~Dawes, D.~L. Thompson, A.~F. Wagner, and M.~Minkoff, Interpolating moving least-squares
methods for fitting potential energy surfaces: A strategy for efficient automatic data point
placement in high dimensions, J. Chem. Phys. \textbf{128} (2008), no.~8, 084107,
doi:10.1063/1.2831790.

\bibitem{DellAccioDiTommaso2016}
F.~Dell'Accio and F.~Di Tommaso, Complete {H}ermite--{B}irkhoff interpolation on scattered
data by combined {S}hepard operators, J. Comput. Appl. Math. \textbf{300} (2016), 192--206,
doi:10.1016/j.cam.2015.12.016.

\bibitem{DellAccioDiTommasoSurvey}
F.~Dell'Accio and F.~Di Tommaso, Scattered data interpolation by {S}hepard's like methods:
classical results and recent advances, Dolomites Res. Notes Approx. \textbf{9} (2016), Special
Issue, 32--44, doi:10.14658/pupj-drna-2016-Special\_Issue-5.

\bibitem{DellAccioDiTommasoHormann2018}
F.~Dell'Accio, F.~Di Tommaso, and K.~Hormann, Reconstruction of a function from
{H}ermite--{B}irkhoff data, Appl. Math. Comput. \textbf{318} (2018), 51--69,
doi:10.1016/j.amc.2017.05.060.

\bibitem{Farwig1986JCAM}
R.~Farwig, Multivariate interpolation of arbitrarily spaced data by moving least squares
methods, J. Comput. Appl. Math. \textbf{16} (1986), no.~1, 79--93,
doi:10.1016/0377-0427(86)90175-5.

\bibitem{Farwig1986}
R.~Farwig, Rate of convergence of {S}hepard's global interpolation formula, Math. Comp.
\textbf{46} (1986), no.~174, 577--590, doi:10.1090/S0025-5718-1986-0829627-0.

\bibitem{Fischer1918}
E.~Fischer, {\"U}ber die {D}ifferentiationsprozesse der {A}lgebra, J. Reine Angew. Math. \textbf{148} (1918), 1--78, doi:10.1515/crll.1918.148.1.

\bibitem{KomargodskiLevin2006}
Z.~Komargodski and D.~Levin, Hermite type moving-least-squares approximations, Comput. Math. Appl. \textbf{51} (2006), no.~8, 1223--1232, doi:10.1016/j.camwa.2006.04.005.

\bibitem{LancasterSalkauskas1981}
P.~Lancaster and K.~\v{S}alkauskas, Surfaces generated by moving least squares methods, Math. Comp. \textbf{37} (1981), no.~155, 141--158, doi:10.1090/S0025-5718-1981-0616367-1.

\bibitem{Levin1998}
D.~Levin, The approximation power of moving least-squares, Math. Comp. \textbf{67} (1998), no.~224, 1517--1531, doi:10.1090/S0025-5718-98-00974-0.

\bibitem{LipmanCohenOrLevin2006}
Y.~Lipman, D.~Cohen-Or, and D.~Levin, Error bounds and optimal neighborhoods for MLS
approximation, \emph{Symposium on Geometry Processing} (A.~Sheffer and K.~Polthier, eds.),
Eurographics Association, 2006, pp.~71--80, doi:10.2312/SGP/SGP06/071-080.

\bibitem{McLain1974}
D.~H. McLain, Drawing contours from arbitrary data points, Comput. J. \textbf{17} (1974), no.~4, 318--324, doi:10.1093/comjnl/17.4.318.

\bibitem{McLain1976}
D.~H. McLain, Two dimensional interpolation from random data, Comput. J. \textbf{19} (1976), no.~2, 178--181, doi:10.1093/comjnl/19.2.178.

\bibitem{Mirzaei2015}
D.~Mirzaei, Analysis of moving least squares approximation revisited, J. Comput. Appl.
Math. \textbf{282} (2015), 237--250, doi:10.1016/j.cam.2015.01.007.

\bibitem{MirzaeiSchabackDehghan2012}
D.~Mirzaei, R.~Schaback, and M.~Dehghan, On generalized moving least squares and diffuse derivatives, IMA J. Numer. Anal. \textbf{32} (2012), no.~3, 983--1000, doi:10.1093/imanum/drr030.

\bibitem{NarcowichWard1994}
F.~J. Narcowich and J.~D. Ward, Generalized {H}ermite interpolation via matrix-valued conditionally positive definite functions, Math. Comp. \textbf{63} (1994), no.~208, 661--687, doi:10.1090/S0025-5718-1994-1254147-6.

\bibitem{NetuzhylovSonarYomsatieankul2007}
H.~Netuzhylov, T.~Sonar, and W.~Yomsatieankul, Finite difference operators from moving
least squares interpolation, ESAIM Math. Model. Numer. Anal. \textbf{41} (2007), 959--974,
doi:10.1051/m2an:2007042.

\bibitem{Renka1988}
R.~J. Renka, Multivariate interpolation of large sets of scattered data, ACM Trans. Math. Software
\textbf{14} (1988), no.~2, 139--148, doi:10.1145/45054.45055.

\bibitem{SauerXu1995}
T.~Sauer and Y.~Xu, On multivariate {H}ermite interpolation, Adv. Comput. Math. \textbf{4} (1995), no.~1, 207--259, doi:10.1007/BF03177515.

\bibitem{Shapiro1989}
H.~S. Shapiro, An algebraic theorem of {E}.~{F}ischer, and the holomorphic {G}oursat problem, Bull. London Math. Soc. \textbf{21} (1989), no.~6, 513--537, doi:10.1112/blms/21.6.513.

\bibitem{Sonar2005}
T.~Sonar, Difference operators from interpolating moving least squares and their deviation
from optimality, ESAIM Math. Model. Numer. Anal. \textbf{39} (2005), 883--908,
doi:10.1051/m2an:2005039.

\bibitem{SteinWeiss1971}
E.~M. Stein and G.~Weiss, \emph{Introduction to {F}ourier Analysis on {E}uclidean Spaces},
Princeton Mathematical Series, vol.~32, Princeton University Press, Princeton, NJ, 1971.

\bibitem{SunWangChengHuang2015}
F.~X. Sun, J.~F. Wang, Y.~M. Cheng, and A.~X. Huang, Error estimates for the interpolating moving
least-squares method in $n$-dimensional space, Appl. Numer. Math. \textbf{98} (2015), 79--105,
doi:10.1016/j.apnum.2015.08.001.

\bibitem{ToanMaiLongManh2026}
D.~V. Toan, T.~T.~T. Mai, T.~V. Long, and P.~V. Manh, Multivariate {H}ermite interpolation with
interpolation conditions induced by harmonic polynomials, J. Approx. Theory \textbf{318} (2026),
106303, doi:10.1016/j.jat.2026.106303.

\bibitem{TokmakovWagnerMinkoffThompson2007}
I.~V. Tokmakov, A.~F. Wagner, M.~Minkoff, and D.~L. Thompson, Gradient incorporation in
one-dimensional applications of interpolating moving least-squares methods for fitting
potential energy surfaces, Theor. Chem. Acc. \textbf{118} (2007), no.~4, 755--767,
doi:10.1007/s00214-007-0358-7.

\bibitem{Wendland2001}
H.~Wendland, Local polynomial reproduction and moving least squares approximation, IMA J.
Numer. Anal. \textbf{21} (2001), 285--300, doi:10.1093/imanum/21.1.285.

\bibitem{Wendland2005}
H.~Wendland, \emph{Scattered Data Approximation}, Cambridge Monographs on Applied and Computational Mathematics, vol.~17, Cambridge University Press, Cambridge, 2005, doi:10.1017/CBO9780511617539.

\bibitem{Wu1992}
Z.~Wu, Hermite--{B}irkhoff interpolation of scattered data by radial basis functions, Approx. Theory Appl. \textbf{8} (1992), no.~2, 1--10, doi:10.1007/BF02836101.

\bibitem{Zuppa2003}
C.~Zuppa, Error estimates for moving least square approximations, Bull. Braz. Math.
Soc. (N.S.) \textbf{34} (2003), no.~2, 231--249, doi:10.1007/s00574-003-0010-7.

\end{thebibliography}
\end{document}